\documentclass[twoside, 12pt, a4paper]{amsart}
\usepackage[a4paper,hmargin=1.15in,vmargin=1.15in]{geometry}
\usepackage{amssymb}
\usepackage[hidelinks]{hyperref}
\newcommand{\Q}{\mathbb Q}
\newcommand{\Z}{\mathbb Z}
\newcommand{\Gm}{\mathbb G_m}
\newcommand{\End}{\operatorname{End}}
\newcommand{\Hom}{\operatorname{Hom}}
\newcommand{\Gal}{\operatorname{Gal}}
\newcommand{\GL}{\operatorname{GL}}
\newcommand{\PGL}{\operatorname{PGL}}
\newcommand{\SB}{\operatorname{SB}}
\newcommand{\Alg}{\operatorname{Alg}}
\newcommand{\ed}{\operatorname{ed}}
\newcommand{\ind}{\operatorname{ind}}
\newcommand{\trdeg}{\operatorname{tr.deg}}
\newcommand{\Br}{\operatorname{Br}}
\newcommand{\Ch}{\operatorname{Ch}}
\newcommand{\Ker}{\operatorname{Ker}}
\newcommand{\wM}{\tilde{M}}
\newcommand{\wK}{\tilde{K}}
\newcommand{\oR}{\bar R}
\newcommand{\sep}{\mathrm{sep}}
\newcommand{\PP}{\mathbb P}
\newcommand{\Tr}{\operatorname{Tr}}
\newcommand{\SL}{\operatorname{SL}}
\newcommand{\SO}{\operatorname{SO}}
\newcommand{\Nrd}{\operatorname{Nrd}}
\newcommand{\oK}{\bar K}
\newtheorem{theorem}{Theorem}[section]
\newtheorem{proposition}[theorem]{Proposition}
\newtheorem{lemma}[theorem]{Lemma}
\newtheorem{corollary}[theorem]{Corollary}
\theoremstyle{remark}
\newtheorem{remark}[theorem]{Remark}
\numberwithin{equation}{section}
\title[Essential dimension of simple algebras in characteristic $p$]
{Essential dimension of simple algebras in characteristic $p$}
\author{Sanghoon Baek}
\address{Department of Mathematical Sciences, KAIST,\newline
291 Daehak-ro, Yuseong-gu, Daejeon 34141, Republic of Korea}
\email{sanghoonbaek@kaist.ac.kr}
\urladdr{https://mathsci.kaist.ac.kr/~sbaek/}
\thanks{Supported by the National Research Foundation of Korea (NRF)
grant funded by the Korea government (MSIT) (No. RS-2026-25471364).}
\subjclass[2020]{Primary 16K20; Secondary 12G05, 16K50, 16S35, 20G15}
\keywords{Essential dimension, central simple algebras, $p$-algebras,
crossed products, Brauer groups, algebraic tori}
\begin{document}
\begin{abstract}
We determine the essential $p$-dimension of central simple algebras in
characteristic $p$, which completes the computation over all fields. For
algebras of degree $p^n$ and exponent dividing $p^m$, where $1\le m\le n$
and $n\ge2$, the value is $p^{2n-2}+p^{n-m}$ if $(p,m)\ne(2,1)$, and
$2^{2n-4}+2^{n-1}$ if $(p,m)=(2,1)$. For the lower bounds, we
specialize Brauer classes split by an unramified extension to classes of
torsors under tori.

In characteristic $2$, we show that the essential dimension is $5$ for
$\PGL(4)$ and $8$ for algebras of degree $8$ and exponent dividing $2$, as in
characteristic different from~$2$. As applications, we determine the
essential $p$-dimension of split simple groups of type $A$ in
characteristic $p$ and show that over an arbitrary field the essential dimension
of $\PGL(12)$ is $5$ if the field contains all cube roots of unity and $6$
otherwise. In characteristic $p$, we also prove the existence of noncrossed
products of exponent $p$.
\end{abstract}
\maketitle

\section{Introduction}

Let $F$ be a field and $p$ a prime. For positive integers $e\mid d$, let
$\Alg(d,e)$ be the functor taking a field extension $K/F$ to the set
$\Alg(d,e)(K)$ of isomorphism classes of central simple $K$-algebras of
degree $d$ and exponent dividing $e$. The essential
$p$-dimension $\ed_p(\Alg(d,e))$ measures how many parameters are
required to define all such algebras up to field extensions of degree
prime to $p$ (see Section~\ref{prelim}). The functor $\Alg(d,e)$ is
isomorphic to $H^1(-,\GL(d)/\mu_e)$, and $\Alg(d,d)$ to $H^1(-,\PGL(d))$
\cite[Example~1.1]{BMinv}. Hence, $\ed_p(\Alg(d,e))=\ed_p(\GL(d)/\mu_e)$ and
$\ed_p(\Alg(d,d))=\ed_p(\PGL(d))$.

In characteristic different from $p$, the values of
$\ed_p(\Alg(p^n,p^m))$ were determined for $n=2$ by Merkurjev
\cite[Theorem~1.1]{MerkurjevSquare} and in \cite[Corollary~1.3 and
Remark~8.2]{BM}, and the computation was completed in
\cite[Theorem~1.1]{Baek}.
Ruozzi proved the upper bound $\ed_p(\PGL(p^n))\le p^{2n-2}+1$ for $n\ge2$ over an arbitrary
field \cite[Theorem~1.2]{Ruozzi}.
In characteristic~$2$, the inequality
$\ed_2(\Alg(2^n,2))\le2^{2n-2}$ for $n\ge3$ was proved in
\cite[Theorem~1.1(ii)]{BaekInv}. Over an algebraically closed field of characteristic $p$, McKinnie proved
$\ed_p(\Alg(p^n,p))\ge n+1$ \cite[Corollary~5.10]{McKinnieSymbols}, and Chapman and McKinnie proved
$\ed_p(\Alg(p^{\ell m},p^m))\ge\ell+1$ for $\ell\ge2$ and $m\ge1$ \cite[Theorem~5.4]{CMrank}. We prove the following theorem.

\begin{theorem}\label{main}
Let $F$ be a field of characteristic $p$ and let $n$ and $m$ be integers
with $1\le m\le n$ and $n\ge2$. Then
\[
 \ed_p(\Alg(p^n,p^m))=
 \begin{cases}
 p^{2n-2}+p^{n-m}&\text{if }(p,m)\ne(2,1),\\
 2^{2n-4}+2^{n-1}&\text{if }(p,m)=(2,1).
 \end{cases}
\]
In particular, $\ed_p(\PGL(p^n))=p^{2n-2}+1$.
\end{theorem}

Among the values of $\ed_p(\Alg(p^n,p^m))$ with $n\ge2$, only
$\ed_2(\Alg(4,2))$ depends on the characteristic. We have
$\ed_2(\Alg(4,2))=4$ in characteristic different from $2$
\cite[Remark~8.2]{BM} and $\ed_2(\Alg(4,2))=3$ in characteristic $2$
(Remark~\ref{four-two}; see also \cite[Theorem~1.1]{BaekCR} if
$\mathbb F_4\subset F$).

The lower bounds in \cite{Baek} were proved by a short argument
using results of Ofek \cite[Theorem~1.2(1)]{Ofek} and of Chernousov
and Merkurjev \cite[Theorem~1.1]{ChM}, both of which require
characteristic different from $p$. The earlier lower bounds in
\cite{BM,MerkurjevSquare,MerkurjevLower} are based on residues of
Brauer classes, but a $p$-primary class can be wildly ramified in residue
characteristic $p$. We replace residues by a specialization map
defined for Brauer classes split by an unramified extension
(Lemma~\ref{specialization}). Before specializing, we pass from a field
of definition to an extension of bounded transcendence degree over which
the class is split by an unramified extension (see the proof of
Proposition~\ref{pairs}).

By primary decomposition, we have
$\ed_p(\PGL(d))=\ed_p(\PGL(p^n))$ for the largest power $p^n$ of $p$
dividing $d$ (see \cite[Lemma~8.5(5)]{RY} and \cite[Section~6]{BM}). Together with $\ed_p(\PGL(p))=2$ (see \cite[Lemma~8.5(7)]{RY} and \cite[Example~1.1]{Ruozzi}),
Theorem~\ref{main} and \cite[Theorem~1.1]{Baek} determine
$\ed_p(\PGL(d))$ for every $d$ over an arbitrary field.

\begin{corollary}\label{values}
Let $F$ be a field of characteristic $2$. Then
\[
 \ed(\PGL(4))=\ed_2(\PGL(4))=5\quad\text{and}\quad
 \ed(\Alg(8,2))=\ed_2(\Alg(8,2))=8.
\]
\end{corollary}

The same equalities hold in characteristic different from $2$ by
\cite[Corollary~1.2]{MerkurjevSquare} and \cite[Corollary~8.3]{BM}.
In characteristic $2$, the bounds $4\le\ed(\PGL(4))\le5$ were
obtained in \cite[Proposition~3.1]{BaekChar2} and
\cite[Section~1.3 and Corollary~3.10(a)]{LRRS}, and the inequality
$\ed(\Alg(8,2))\le8$ over an algebraically closed field was proved in
\cite[Theorem~4.2]{CM}. Corollary~\ref{values} resolves
\cite[Problem~6.2(1)]{ABGV} and the first part of
\cite[Problem~6.5]{ABGV}.

By primary decomposition, we have
$\ed(\PGL(6))\le4$ and $\ed(\PGL(12))\le7$ (see \cite[Section~6]{ABGV}).
The value of $\ed(\PGL(6))$ is $3$ if
the characteristic of $F$ is different from $2$ and $\mu_3(F_\sep)\not\subset F$,
and $2$ otherwise (\cite[Section~6]{ABGV} and
Proposition~\ref{pgl-six}).

\begin{corollary}\label{twelve}
Let $F$ be a field. Then
\[
 \ed(\PGL(12))=
 \begin{cases}
 5&\text{if }\mu_3(F_\sep)\subset F,\\
 6&\text{otherwise}.
 \end{cases}
\]
Moreover, $\ed(\Alg(12,6))=\ed(\PGL(12))-1$ if the
characteristic of $F$ is different from $2$, and $\ed(\Alg(12,6))=3$
otherwise.
\end{corollary}

We obtain $\ed(\PGL(12))=6$ over $\mathbb F_2$ and $5$ over $\mathbb F_4$,
whereas $\ed(\PGL(6))=2$ over both fields.
For the lower bounds when $\mu_3(F_\sep)\not\subset F$, we use a cubic
character ramified at a point of degree $2$ on the projective line.
For $\PGL(12)$, we extend the proof of Theorem~\ref{main} for $\PGL(4)$,
and the valuation at the point raises the lower bound by one
(Lemma~\ref{cubic-torus}).
By primary decomposition, $\ed(\Alg(12,e))$ is equal to $\ed(\Alg(4,2))$
for $e=2$, to $\ed(\PGL(3))=2$ for $e=3$ (see \cite[Section~6]{ABGV}) and
to $\ed(\PGL(4))=5$ for $e=4$. Corollary~\ref{twelve} thus completes the
computation of $\ed(\Alg(12,e))$ for every $e$.

A central division algebra is called a noncrossed product if no
maximal subfield of the algebra is Galois over the center. In
characteristic different from $p$, division algebras of exponent $p$
that are noncrossed products over every extension of the center
of degree prime to $p$ were constructed in \cite[Corollary~1.2]{Baek},
answering \cite[Problem~2.1]{ABGV}. Over an infinite field of
characteristic $p$, the generic division algebra of degree $p^n$ and
exponent $p^m$ remains a noncrossed product after every such extension
for $n\ge3$ and $2\le m\le n$ by \cite[Corollary~2.2.2]{McKinnie}.
Corollary~\ref{noncrossed} extends the construction of \cite{Baek} to
characteristic $p$. For odd $p$, we use Theorem~\ref{main} in place of
\cite[Theorem~1.1]{Baek} in the proof of \cite[Corollary~1.2]{Baek}. For $p=2$,
we use Lemma~\ref{nc-comparison} together with
Proposition~\ref{rigid-two} for $n\ge5$ and
Lemma~\ref{nc-sixteen} for $n=4$.

\begin{corollary}\label{noncrossed}
Let $F$ be a field of characteristic $p$ and let $n\ge3$ be an
integer with $n\ge4$ if $p=2$. There is a central division algebra
$D$ of degree $p^n$ and exponent $p$ over a field extension $K/F$ such
that for every extension $K'/K$ of degree prime to $p$, the
algebra $D_{K'}$ is a noncrossed product and, if $p$ is odd, the group
$\Gal(S/K')$ embeds in $(\Z/p)^2$ for every Galois subfield $S$ of
$D_{K'}$.
\end{corollary}

The hypotheses on $n$ in Corollary~\ref{noncrossed} are necessary by
\cite[Corollary~1.3]{RS} in degree $p^2$ and by \cite[Theorem~1]{Rowen}
in degree $8$ and characteristic $2$. For odd $p$, the
algebra $D$ of Corollary~\ref{noncrossed} contains a Galois subfield
with group $(\Z/p)^2$ after an extension of degree
prime to $p$ \cite[Theorem~1.2]{RS}. Over a $2$-closed field, every
noncrossed product of degree $16$ and exponent $2$ has a separable maximal
subfield whose Galois closure is a Galois splitting field of minimal degree
$32$ (Remark~\ref{galois-closure}(2); cf.\ \cite[Problem~2.4]{ABGV}).

Chernousov and Merkurjev \cite[Theorem~1.1]{ChM} computed the essential
$p$-dimension of the split simple groups $\SL(d)/\mu_e$ of type $A$ in terms
of $\ed_p(\Alg(d,e))$ in characteristic different from $p$. We prove the
analogous formula in characteristic $p$ using the specialization in
Section~\ref{algebra-section}.

\begin{corollary}\label{typeA}
Let $F$ be a field of characteristic $p$, let $e$ be a divisor of a
positive integer $d$, and let $p^n$ and $p^m$ be the largest powers of
$p$ dividing $d$ and $e$, respectively. If $1\le m<n$, then
\[
 \ed_p(\SL(d)/\mu_e)=\ed_p(\Alg(p^n,p^m))+1.
\]
Moreover, $\ed(\SL(4)/\mu_2)=4$ if $p=2$.
\end{corollary}

As $\SL(4)/\mu_2$ is isomorphic to the split special orthogonal group
$\SO(6)$, the last equality determines
$\ed(\SO(6))$ in characteristic $2$, which over an algebraically
closed field was known to be $3$ or $4$ \cite[Theorem~2.2(c)]{BC}.

The upper bounds follow from \cite[Lemma~7.1]{BM},
Proposition~\ref{quiver} and Lemma~\ref{subfields}, and for exponent $2$ from the argument in
\cite{BaekInv} together with \cite[Theorem~6.10]{BGT}.
For the lower bounds, we extend the proof of \cite[Theorem~6.1]{BM},
which starts with a Brauer class split by an elementary abelian
extension of degree $p^n$.
After a field extension of $F$ as in Section~\ref{torus-section}, let
$L=F(\chi_1,\ldots,\chi_r)$ for linearly independent characters
$\chi_i\in\Ch(F)$ of order $p$ and let $t_1,\ldots,t_r$ be variables.
We obtain a lower bound on the essential $p$-dimension of a generic torsor under
a torus (Corollary~\ref{generic}) from the formula of L\"otscher, MacDonald,
Meyer and Reichstein for tori \cite[Corollary~5.1]{LMMR} and
Lemma~\ref{lattice}. The Brauer class
$\alpha$ of the torsor has index $p^{n-r}$ after adjoining $L$
(Corollary~\ref{index}).
Let $D$ be the division algebra of degree $p^n$ with class
$\alpha+\sum_i\chi_i\cup(t_i)$. In Section~\ref{algebra-section}, we specialize descents
of $D$ to torsors under the torus. For suitable~$r$,
every descent of $D$ of exponent dividing $p^m$ contains $L$ after a finite
extension inside a $p$-closure of the center of $D$ (Propositions~\ref{lower} and~\ref{lower-two}). Lemma~\ref{inseparable-descent} treats the inseparable residue
field extensions arising in characteristic $p$.
We prove Theorem~\ref{main} and Corollary~\ref{values} in
Section~\ref{proof-section} and Corollaries~\ref{twelve}--\ref{typeA}
in Sections~\ref{twelve-section}--\ref{typeA-section}, respectively.

\section{Preliminaries}\label{prelim}

By an algebraic group we mean a smooth affine group scheme of finite
type over a field. Write $K_\sep$ for a separable closure of a field $K$
and use subscripts for scalar extension. For a finite commutative
$K$-algebra $K'$, write $R_{K'/K}$ for the Weil restriction of scalars
from $K'$ to $K$, and
write $\SB(A)$ for the Severi--Brauer variety of a central simple
algebra $A$.
\subsection{Essential dimension}
For an affine group scheme $G$ of finite type over $F$ and a field
extension $K/F$, let $H^1(K,G)$ denote the set of isomorphism classes of
$G$-torsors over $K$ in the fppf topology. If $G$ is smooth, then
$H^1(K,G)$ is the Galois cohomology set
$H^1(\Gal(K_\sep/K),G(K_\sep))$.
An object over $K$ descends to, or is defined over, a field $K_0$ with
$F\subset K_0\subset K$ if it is isomorphic to the scalar extension of an
object over $K_0$, called a descent. We call $K_0$ a field of definition. For
$\xi\in H^1(K,G)$, the essential dimension $\ed(\xi)$ is the least
$\trdeg_F(K_0)$ among fields of definition of $\xi$, and the essential
$p$-dimension $\ed_p(\xi)$ is the least $\ed(\xi_{K'})$ over extensions
$K'/K$ of degree prime to $p$. The essential dimension $\ed(G)$ is the
supremum of $\ed(\xi)$ over all $K/F$ and $\xi$, and $\ed_p(G)$ is the
supremum of $\ed_p(\xi)$ (see \cite[Sections~2a and~2b]{MerkurjevSurvey}
and \cite[Section~6]{RY}).

For $A\in\Alg(d,e)(K)$, descents are taken in $\Alg(d,e)$, and we
write $\ed_p^{\Alg(d,e)}(A)$, $\ed(\Alg(d,e))$ and
$\ed_p(\Alg(d,e))$ for the corresponding dimensions. The essential
dimension and the essential $p$-dimension do not increase under base
field extensions \cite[Proposition~2.5(1)]{MerkurjevSurvey}.

A representation $V$ of $G$ is generically free if the scheme-theoretic
stabilizers of the points of a nonempty open subset of $V$ are trivial.
For such $V$, we have
\begin{equation}\label{free-bound}
 \ed_p(G)\le\ed(G)\le\dim V-\dim G
\end{equation}
by \cite[Proposition~3.13]{MerkurjevSurvey}.

\subsection{\texorpdfstring{Brauer groups and $p$-closed fields}{Brauer groups and p-closed fields}}\label{brauer-section}
Let $\Br(K)$ be the Brauer group of $K$, $\Br_e(K)$ the $e$-torsion
subgroup of $\Br(K)$ for $e\ge1$, and $\Ch(K)$ the group of continuous
characters $\Gal(K_\sep/K)\to\Q/\Z$. For $\chi\in\Ch(K)$, write $\chi$ also for the
restriction of $\chi$ to a field extension of $K$, $K(\chi)$
for the fixed field of $\Ker\chi$, and $K(\chi_1,\ldots,\chi_r)$ for the
composite of the fields $K(\chi_i)$. Under $\Ch(K)\simeq H^2(K,\Z)$,
the cup product induces the bilinear pairing $(\chi,c)\mapsto\chi\cup(c)$
from $\Ch(K)\times K^\times$ to $\Br(K)$ \cite[Section~2.1]{BM}. For a
field extension or a finite \'etale $K$-algebra $S$, let
$\Br(S/K)=\Ker(\Br(K)\to\Br(S))$ and $\Br_e(S/K)=\Br(S/K)\cap\Br_e(K)$.
We have $\Br(K(\chi)/K)=\chi\cup K^\times$. If $K$ has characteristic
$p$, we identify the additive group $\mathbb F_p$ with $\frac1p\Z/\Z$
by $1\mapsto1/p+\Z$ and let $\wp(y)=y^p-y$. For $a\in K$, we define $\psi_a\in\Ch(K)$ by
$\psi_a(\sigma)=\sigma(y)-y$ for $\sigma\in\Gal(K_\sep/K)$ and $y\in K_\sep$
with $\wp(y)=a$. By
Artin--Schreier theory, $a\mapsto\psi_a$ is a homomorphism from $K$ onto the
$p$-torsion subgroup of $\Ch(K)$ with kernel $\wp(K)$.

The following criterion is a consequence of the double centralizer theorem
and the description of modules over central simple algebras
\cite[Theorem~1.5 and Proposition~1.10]{KMRT}.

\begin{lemma}\label{embed}
Let $K'/K$ be a finite field extension, let $q\ge1$ be an integer
and let $\alpha\in\Br(K)$. There is a central simple $K$-algebra of
degree $[K':K]q$ with class $\alpha$ containing $K'$ if and only if
$\ind(\alpha_{K'})$ divides $q$.
\end{lemma}

In particular, a finite field extension $K'/K$ embeds in a central
division $K$-algebra $D$ if and only if
$[K':K]\ind(D_{K'})=\deg D$. For a finite group $\Delta$, a
$\Delta$-Galois subfield of a central simple $K$-algebra is a subfield
Galois over $K$ with group $\Delta$.

A field $K$ is $p$-closed if every finite extension of $K$ has
$p$-power degree, equivalently if $K$ has no nontrivial extension of
degree prime to $p$. Every field $K$ has a $p$-closure, that is, a
$p$-closed algebraic extension in which every finite subextension has
degree prime to $p$ (a $p$-special closure in
\cite[Proposition~101.16]{EKM}).
A $p$-closed field of characteristic $p$ need not be perfect.
Every finite separable extension of a $p$-closed field is a tower of
cyclic extensions of degree $p$, since the Galois closure of the
extension has $p$-power degree and every maximal subgroup of a finite
$p$-group is normal of index $p$.

\begin{lemma}\label{closed}
Let $K\subset M$ be fields. An $M$-point of a finite \'etale $K$-scheme
is defined over a finite separable extension of $K$ in $M$.
If $K$ is algebraically closed in $M$, the point is defined
over $K$, and $K$ is $p$-closed whenever $M$ is $p$-closed.
\end{lemma}

\begin{proof}
The residue field of the image of the point is a finite separable
extension of $K$ in $M$ over which the point is defined, and equals
$K$ if $K$ is algebraically closed in $M$. If moreover $M$ is
$p$-closed, every extension of $K$ of degree prime to $p$ embeds in $M$
\cite[Lemma~6.1]{MerkurjevCM}, hence is trivial.
\end{proof}

We shall use the following theorem of Rowen and Saltman.

\begin{lemma}[{\cite[Theorem~1.2]{RS}}]\label{subfields}
Let $B$ be a central division algebra of degree $p^n$ with $n\ge2$ over
a field $K$. Then there is an extension $K'/K$ of degree prime to $p$
such that $B_{K'}$ contains a $(\Z/p)^2$-Galois subfield. In particular,
if $K$ is $p$-closed, then $B$ contains a $(\Z/p)^2$-Galois subfield.
\end{lemma}

By the following lemma, it suffices to find Galois subfields in a
generic algebra.

\begin{lemma}[cf.\ {\cite[Theorem~2.2]{RS}}]\label{specialize-subfield}
Let $\Delta$ be a finite group and $n\ge1$ an integer. Let $G$ be an
algebraic group over $F$ with a homomorphism $G\to\PGL(p^n)$, let
$U\to Z$ be a versal $G$-torsor over an
integral variety $Z$, and let $A$ be the central simple
$F(Z)$-algebra associated with the generic fiber. Suppose that
$A_E$ contains a $\Delta$-Galois subfield for an extension
$E/F(Z)$ of degree prime to $p$. Then every central division algebra
$B$ associated with a $G$-torsor over a field extension $K/F$ contains a
$\Delta$-Galois subfield after an extension of $K$ of degree prime to
$p$.
\end{lemma}

\begin{proof}
Let $A_Z$ be the Azumaya algebra over $Z$ associated with $U$. Over a nonempty open
subset $Z_0\subset Z$, the normalization $Y$ of $Z_0$ in $E$ is finite
locally free of rank $[E:F(Z)]$, and the given subfield extends to a
Galois $\Delta$-algebra over $Y$ embedded fiberwise in the pullback of
$A_Z$ (cf.\ \cite[Lemma~5.2(1)]{Baek}). As finite fields have trivial
Brauer group, $K$ is infinite. Hence, there is a point $z\in Z_0(K)$
with $(A_Z)_z\simeq B$ by versality \cite[Part~I, Definition~5.1(2)]{GMS}. For the points $y_i$ of
the fiber of $Y$ over $z$, with residue fields $K_i$, the rank $[E:F(Z)]$ is a sum
of multiples of the degrees $[K_i:K]$. Hence, $[K_i:K]$ is prime to
$p$ for some $i$. Then $B_{K_i}$ is a division algebra, as $\deg B$ is a power
of $p$. Therefore, the fiber of the Galois $\Delta$-algebra at $y_i$ is
a $\Delta$-Galois subfield of $B_{K_i}$.
\end{proof}

\subsection{Tori}\label{monomial}
For a group scheme $H$ of multiplicative type over a field $K$, we
write $H^*=\Hom_{K_\sep}(H_{K_\sep},\Gm)$ for the character group of $H$.
For a finite set $X$, we write $\Z^X$ for the group of maps
$f\colon X\to\Z$, $x\mapsto f_x$, with coordinate basis $(e_x)_{x\in X}$, so that $f=\sum_{x\in X}f_xe_x$.

Let $S$ be a finite \'etale algebra over a field $K$
and let $e\ge1$ be an integer. Let $X$ be the set of $K$-algebra
homomorphisms $S\to K_\sep$, and let $T=R_{S/K}(\Gm)/\mu_e$, with
$\mu_e$ embedded diagonally. Then $R_{S/K}(\Gm)^*=\Z^X$, on which
$\Gal(K_\sep/K)$ acts by $\sigma(e_x)=e_{\sigma x}$, and
$T^*=\{f\in\Z^X\mid\sum_{x\in X}f_x\in e\Z\}$. Let $T_0=R_{S/K}(\Gm)/\Gm$.
By Hilbert's Theorem~90 and Shapiro's lemma
\cite[Section~29.A]{KMRT},
the connecting map of
\begin{equation}\label{quasi}
 1\to\Gm\to R_{S/K}(\Gm)\to T_0\to1
\end{equation}
identifies $H^1(K,T_0)$ with $\Br(S/K)$.

\begin{lemma}[cf.\ {\cite[(2.7)]{BM}}]\label{torus}
The natural homomorphism $T\to T_0$ induces an
isomorphism $H^1(K,T)\simeq\Br_e(S/K)$, compatible with field
extensions of $K$.
\end{lemma}

\begin{proof}
The quotient of \eqref{quasi} by $\mu_e$ is an exact sequence
\[
 1\to\Gm/\mu_e\to T\to T_0\to1,
\]
and $t\mapsto t^e$ identifies $\Gm/\mu_e$
with $\Gm$. By naturality of connecting maps, the connecting map of the
quotient sequence on $\Br(S/K)$ is multiplication by $e$. As
$H^1(K,\Gm)=0$, the lemma follows.
\end{proof}

Now let $W$ be a permutation group of a finite set $X$ of cardinality
$d\ge1$, and let $e\ge1$ be an integer. Let $V$ be an $F$-vector
space with a basis indexed by $X$, and let $\Gm^X\subset\GL(V)$ be
the diagonal torus. The group $W$ acts on $V$ and on $\Gm^X$ by
permuting the coordinates.
Let $P=\Gm^X/\mu_e$, with $\mu_e$ embedded diagonally, and let
$G=P\rtimes W$. As $\mu_e$ acts on $V$ by scalars, the action of
$\Gm^X\rtimes W$ on $V$ induces a homomorphism $G\to\PGL(V)$.
For a field extension $K/F$ and $\xi\in H^1(K,G)$, let $A_\xi$ be
the central simple $K$-algebra of degree $d$ corresponding to
the image of $\xi$ in $H^1(K,\PGL(V))$.
For $\eta\in H^1(K,W)$, let $K_\eta$ be the finite \'etale
$K$-algebra corresponding to the twist of $X$ by $\eta$.

\begin{lemma}\label{twist}
Let $K/F$ be a field extension and let $\eta\in H^1(K,W)$.
Let $S=K_\eta$ and $T=R_{S/K}(\Gm)/\mu_e$.
Twisting induces a bijection from $H^1(K,T)$
onto the fiber of $H^1(K,G)\to H^1(K,W)$ over $\eta$.
The composite with $\xi\mapsto[A_\xi]$ is the isomorphism of
Lemma~\ref{torus}.
\end{lemma}

\begin{proof}
Since $S$ corresponds to the twist of $X$ by $\eta$, twisting
takes $\Gm^X\subset\GL(V)$ to $R_{S/K}(\Gm)\subset\GL(S)$, and hence
$P\to\PGL(V)$ to $T\to\PGL(S)$, which factors through $T_0$. By
\cite[Proposition~28.11]{KMRT}, the twisting map sends $H^1(K,T)$ onto
the fiber. As $\eta$ lifts to $\GL(V)$, the map
$H^1(K,T_0)\to H^1(K,\PGL(S))$ followed by twisting and the Brauer class
is the connecting map of \eqref{quasi}. Thus, the composite in the
statement is the isomorphism of Lemma~\ref{torus}, and the twisting map
is injective.
\end{proof}

\section{Algebras with a Galois subalgebra}\label{pairs-section}

Let $\Gamma$ be a finite group and let $q\ge1$ be an integer. Let
$V=\bigoplus_{\gamma\in\Gamma}V_\gamma$ with $V_\gamma=F^q$ for every
$\gamma\in\Gamma$. Let $S\subset\End(V)$ be the subalgebra of
endomorphisms acting on every $V_\gamma$ by a scalar $z_\gamma$. With
the action $(\delta z)_\gamma=z_{\gamma\delta}$ for $z=(z_\gamma)\in S$ and
$\delta\in\Gamma$, the algebra $S$ is a split Galois $\Gamma$-algebra
\cite[Section~18.B]{KMRT}. The projections onto the $V_\gamma$ are the primitive idempotents of $S$, and
$\delta$ sends the projection onto $V_\gamma$ to the projection onto
$V_{\gamma\delta^{-1}}$. The automorphisms
of $\End(V)$ preserving
$S$ and $\Gamma$-equivariant on $S$ form the group
\[
 \Gamma(q)=\Gamma(q)^\circ\rtimes\Gamma\subset\PGL(V),\qquad
 \Gamma(q)^\circ=\bigl(\prod_{\gamma\in\Gamma}\GL(V_\gamma)\bigr)/\Gm
\]
of dimension $|\Gamma|q^2-1$, where $\Gm$ is embedded
diagonally and $\delta\in\Gamma$ sends $V_\gamma$ to $V_{\delta\gamma}$
by the identity of $F^q$. Such an automorphism permutes the summands
$V_\gamma$ by a permutation of $\Gamma$ commuting with the right
translations, hence by a left translation.

For a field extension $K/F$,
a pair of type $(\Gamma,q)$ over $K$ is a pair $(A,S')$ of a central simple
$K$-algebra $A$ of degree $|\Gamma|q$ and a Galois $\Gamma$-subalgebra
$S'\subset A$ over which $A$ is free. The algebra $A$ is free over $S'$
if and only if the primitive
idempotents of $S'_{K_\sep}$ have rank $q$, so every such pair is
isomorphic over $K_\sep$ to $(\End(V),S)_{K_\sep}$. By Galois descent,
$H^1(K,\Gamma(q))$ classifies the pairs of type $(\Gamma,q)$ over $K$
up to $\Gamma$-equivariant isomorphism. For $q=1$, the group $\Gamma(1)$
lies in the normalizer of the diagonal torus of $\PGL(V)$ and $S'$ is a
maximal \'etale subalgebra of $A$ (cf.~\cite{MRN}).

For a tuple $s=(s_1,\ldots,s_\ell)$ of elements of $\Gamma$, the
conjugation action of $\Gamma(q)$ on $\End(V)^\ell$ preserves the
subspace
\[
 V(s,q)=\bigoplus_{\gamma\in\Gamma,\,1\le i\le\ell}
 \Hom(V_{\gamma s_i},V_\gamma)\subset\End(V)^\ell
\]
of dimension $\ell|\Gamma|q^2$. The subspace $V(s,q)$ consists of the
tuples $(x_i)\in\End(V)^\ell$ with $x_iz=(s_iz)x_i$ for all $i$ and
$z\in S$. For $x=(x_{\gamma,i})\in V(s,q)$,
$a\in\prod_\gamma\GL(V_\gamma)$ and $\delta\in\Gamma$, we have
\[
 (ax)_{\gamma,i}=a_\gamma x_{\gamma,i}a_{\gamma s_i}^{-1},\qquad
 (\delta x)_{\gamma,i}=x_{\delta^{-1}\gamma,i}.
\]

\begin{proposition}\label{quiver}
Let $s$ be a generating tuple of $\Gamma$ of length $\ell\ge2$. Then
the representation $V(s,q)$ of $\Gamma(q)$ is generically free. In
particular,
\[
 \ed(\Gamma(q))\le(\ell-1)|\Gamma|q^2+1.
\]
\end{proposition}

\begin{proof}
The upper bound follows from \eqref{free-bound}. The representation
$V(s,q)$ is generically free if and only if the scheme-theoretic
stabilizer of the generic point of $V(s,q)$ is trivial. As the stabilizer
is compatible with field extensions of $F$, we may assume that $F$ is
algebraically closed.

For $x\in V(s,q)$, the families $(a_\gamma)\in\prod_\gamma\End(V_\gamma)$
satisfying
\[
 a_\gamma x_{\gamma,i}=x_{\gamma,i}a_{\gamma s_i}\qquad\text{for all }\gamma\in\Gamma\text{ and }1\le i\le\ell
\]
form an algebra $C_x$ whose group scheme of units is the stabilizer of $x$
in $\prod_\gamma\GL(V_\gamma)$. As $C_x$ contains the scalars and is the
kernel of a linear map depending linearly on $x$, the points $x$ with
$\dim C_x=1$ form an open subset of $V(s,q)$ on which the stabilizers in
$\prod_\gamma\GL(V_\gamma)$ are the diagonal $\Gm$ and the stabilizers in
$\Gamma(q)^\circ$ are trivial.

To show that the subset is nonempty, let
$x_{1,1}$ be a diagonal matrix with distinct entries, $x_{1,2}$ a
nilpotent Jordan block of size $q$ and every other component the
identity. For $(a_\gamma)\in C_x$, we have $a_\gamma=a_{\gamma s_i}$ for
$\gamma\ne1$. In particular, $a_{s_i}=a_{s_i^2}=\cdots=a_1$, so
$a_\gamma=a_{\gamma s_i}$ also for $\gamma=1$. As the $s_i$ generate $\Gamma$,
all $a_\gamma$ are equal to $a_1$. The matrix $a_1$ is diagonal since it
commutes with $x_{1,1}$ and is scalar since it also commutes with
$x_{1,2}$. Hence, $C_x=F$, and $\Gamma(q)^\circ$ acts generically freely.

Let $g\in\Gamma(q)$ have image $\delta\ne1$ in $\Gamma$. As $g$ sends
the summand for $(\gamma,i)$ to that for $(\delta\gamma,i)$, a vector fixed
by $g$ is determined by one component in each orbit of $g$ on the summands.
Each orbit has length at least $2$, so the vectors fixed by $g$ form a
subspace $V(s,q)^g$ of dimension at most $\ell|\Gamma|q^2/2$.
Let $I$ be the closed subset of
$(\Gamma(q)\setminus\Gamma(q)^\circ)\times V(s,q)$ defined by $gx=x$. As
the fiber of the first projection over $g$ is $V(s,q)^g$ and $\ell\ge2$, we have
\[
 \dim I\le|\Gamma|q^2-1+\ell|\Gamma|q^2/2<\ell|\Gamma|q^2=\dim V(s,q).
\]
Outside the closure of the image of $I$ in $V(s,q)$, the stabilizers have no
$F$-points outside the open subgroup $\Gamma(q)^\circ$. As $F$ is algebraically
closed, the stabilizers lie in $\Gamma(q)^\circ$. Therefore, the points $x$ with $\dim C_x=1$ outside the
closure form a nonempty open subset of $V(s,q)$ on which the
stabilizers in $\Gamma(q)$ are trivial.
\end{proof}

For algebras of degree $|\Gamma|q$ with a $\Gamma$-Galois subfield, the
proposition recovers the inequality of \cite[Corollary~3.10(a)]{LRRS} if
$q=1$. If $q\ge2$ and $\Gamma$ is noncyclic, then for minimal $\ell$ the bound
$\ell|\Gamma|q^2-|\Gamma|q+1$ of \cite[Theorem~1.2]{MR} exceeds the bound of the
proposition by $|\Gamma|q(q-1)$.
In characteristic $p$, equality holds in Proposition~\ref{quiver} for $\Gamma=(\Z/p)^r$ and
$\ell=r$ if $q$ is a power of $p$ (Corollary~\ref{pairs-value}).
By Lemma~\ref{subfields}, the generic division algebra of degree $p^n$
with $n\ge2$ contains a $(\Z/p)^2$-Galois subfield after an extension
of degree prime to $p$. Taking $\ell=2$ and $q=p^{n-2}$, we recover
\cite[Theorem~1.2]{Ruozzi}.

\begin{lemma}\label{descent}
Suppose that $\Gamma$ is generated by at most $\ell\ge2$ elements.
Let $K/F$ be a field extension, let $\alpha\in\Br(K)$, and let $S/K$ be
a Galois field extension with group $\Gamma$ such that $\ind(\alpha_S)$
divides $q$. Let $J/F$ be a finite separable field extension such that
$J_K$ embeds in $S$. Then there exist a field $K_0$ with
$F\subset K_0\subset K$ and a class $\alpha_0\in\Br(K_0)$ such that
$(\alpha_0)_K=\alpha$, the index of $\alpha_0$ over $J_{K_0}$ divides
$[S:J_K]q$, and
\[
 \trdeg_F(K_0)\le(\ell-1)|\Gamma|q^2+1.
\]
\end{lemma}

\begin{proof}
By Lemma~\ref{embed}, there is a central simple $K$-algebra $A$ of
degree $|\Gamma|q$ with class $\alpha$ containing $S$. By
Proposition~\ref{quiver}, the pair $(A,S)$ of type $(\Gamma,q)$ descends to
a pair $(A_0,S_0)$ over a field $K_0$ with
$\trdeg_F(K_0)\le(\ell-1)|\Gamma|q^2+1$.
The embedding of $J_K$ in $S\simeq(S_0)_K$ is a $K$-point of the
finite \'etale scheme of homomorphisms from $J_{K_0}$ to $S_0$. By
Lemma~\ref{closed}, we may replace $K_0$ by a finite extension in $K$
over which the point is defined, so that $J_{K_0}\subset S_0\subset A_0$.
As $\deg A_0=[J:F]\,[S:J_K]q$, the class
$\alpha_0=[A_0]$ has index dividing $[S:J_K]q$ over $J_{K_0}$ by
Lemma~\ref{embed}.
\end{proof}

\section{Essential \texorpdfstring{$p$}{p}-dimension of a torus}
\label{torus-section}

In Sections~\ref{torus-section}--\ref{algebra-section}, fix $n\ge2$,
$1\le m\le n$ and $2\le r\le n$. Let $q=p^{n-r}$, let $\Gamma$ be the additive group $(\Z/p)^r$
and let $Q$ be a $p$-group on $\{1,\ldots,q\}$ containing a cycle of length $q$.
Let $\Gamma$ act on the group $U$ of functions $u\colon\Gamma\to Q$ by
$(\delta u)(\gamma)=u(\gamma-\delta)$ for $\delta,\gamma\in\Gamma$. Then
the $p$-group $W=U\rtimes\Gamma$
acts faithfully and transitively on $X=\Gamma\times\{1,\ldots,q\}$ by
\[
 u(\gamma,j)=(\gamma,u(\gamma)(j)),\qquad
 \delta(\gamma,j)=(\gamma+\delta,j)
\]
for $u\in U$, $\delta\in\Gamma$ and $(\gamma,j)\in X$. The stabilizer
$W_0$ of $(0,1)$ lies in $U$. Let
\begin{equation}\label{hdef}
 h=\begin{cases}
 (r-1)p^rq^2=(r-1)p^{2n-r}&\text{if }(p,m)\ne(2,1),\\
 (r-2)2^{r-1}q^2=(r-2)2^{2n-r-1}&\text{if }(p,m)=(2,1).
 \end{cases}
\end{equation}

Fix a Galois field extension $N/F$ with group $W$. Given any base field
$F_0$, we may take $N$ to be the function field of the regular
representation of $W$ over $F_0$ and $F=N^W$. Let $L=N^U$ and
$S=N^{W_0}$. Then $\Gal(L/F)=\Gamma$, $[S:L]=q$, $[S:F]=p^n$ and
$\Hom_F(S,N)=X$ as $W$-sets. Write $\Gamma^*=\Hom(\Gamma,\Q/\Z)$,
viewed in $\Ch(F)$ via $L/F$, so that $\chi\cup(c)\in\Br_p(L_K/K)$ for
every field extension $K/F$, $\chi\in\Gamma^*$ and $c\in K^\times$. If
$K/F$ is a field extension such that $L_K$ is a field, then $L_K/K$ is
Galois with group $\Gamma$, so every intermediate field of $L_K/K$ is
$J_K$ for some $F\subset J\subset L$, and an extension of $K$ generated by
subfields isomorphic over $K$ to subfields of $L_K$ embeds in $L_K$.

The torus $T=R_{S/F}(\Gm)/\mu_{p^m}$ has dimension $p^n$ and is split
by $N$. By Section~\ref{monomial}, the character group of $T$ is given by
$T^*=\{f\in\Z^X\mid\sum_{x\in X}f_x\in p^m\Z\}$, where $W$ acts on $\Z^X$
by $w(e_x)=e_{wx}$ for the coordinate basis $(e_x)_{x\in X}$.
By Lemma~\ref{torus}, we have isomorphisms compatible with field
extensions $K/F$
\begin{equation}\label{classes}
 H^1(K,T)\simeq\Br_{p^m}(S_K/K).
\end{equation}

The symmetric $p$-rank $\rho(T^*)$ \cite[Definition~1.1]{MacDonald}
is the minimal number of elements of a $W$-invariant subset of $T^*$
that generates a sublattice of index prime to $p$.

\begin{lemma}\label{lattice}
We have $\rho(T^*)\ge h+p^nq+p^{n-m}$.
\end{lemma}

\begin{proof}
For $f\in T^*$, let $b_\gamma=\sum_jf_{(\gamma,j)}$, so that $p^m$ divides
$s=\sum_\gamma b_\gamma$. The map
\[
 \varphi\colon T^*\to\Gamma\oplus\Z/p,\qquad
 f\mapsto\bigl(\textstyle\sum_\gamma b_\gamma\gamma,\ s/p^m+p\Z\bigr)
\]
is $W$-invariant, since $U$ preserves every $b_\gamma$ and translation
by $\delta$ adds $s\delta=0$ to
the first component. The vectors $e_{(\gamma,1)}-e_{(0,1)}$ with
$\gamma\in\Gamma$ and $p^me_{(0,1)}$ lie in $T^*$ and show that $\varphi$
is surjective.

Let $d=p^rq^2$, or $d=2^{r-1}q^2$ if $(p,m)=(2,1)$. We identify
$\{1,\ldots,q\}$ with $\Z/q$ so that $Q$ contains the translations. Then
$W$ contains the group $(\Z/q)^\Gamma\rtimes\Gamma$ of \cite[Section~4]{Baek},
and the first component of $\varphi$ induces the map $\varepsilon$ of
\cite[(4.2)]{Baek} on the lattice $T^*/\Z(1,\ldots,1)$ of \cite[(4.1)]{Baek}.
If the first component of $\varphi(f)$ is nonzero, then $|Wf|\ge d$, since
the orbit of the class of $f$ under $(\Z/q)^\Gamma\rtimes\Gamma$ has at least
$d$ elements by \cite[Lemma~4.1(1)]{Baek}.

If the second component of $\varphi(f)$ is nonzero, then $p^{m+1}\nmid s$. The sum of
the elements of $Wf$ is $W$-invariant, hence a multiple of
$(1,\ldots,1)$ by transitivity, with coordinate sum $|Wf|\,s$. Thus,
$p^n=|X|$ divides $|Wf|\,s$, and $p^{n-m}$ divides $|Wf|$.

Hence, as in the proof of \cite[Proposition~4.2]{Baek} with $\varphi$ in
place of $(\varepsilon,\tau)$, we have $\rho(T^*)\ge rd+p^{n-m}=h+p^nq+p^{n-m}$.
\end{proof}

Let $T'\supset T$ be a quasi-split torus split by $N$, that is, a
product of tori $R_{F'/F}(\Gm)$ with $F\subset F'\subset N$. The torsor
$T'\to T'/T$ is versal \cite[Example~3.3]{MerkurjevLower}, and the
generic fiber, called the generic $T$-torsor, has
essential $p$-dimension $\ed_p(T)$ \cite[Theorems~2.9 and~4.1]{MerkurjevCM}.
Let $E_0=F(T'/T)$, let $E$ be a $p$-closure of $E_0$, and let
$\alpha\in\Br_{p^m}(S_E/E)$ be the class under \eqref{classes} of the
generic $T$-torsor over $E$. As $T'$ is a rational variety, $F$ is algebraically closed in
$E_0\subset F(T')$. Hence, $N_E$ is a field, since the
degree of every finite subextension of $E/E_0$ is prime to $p$.

\begin{corollary}\label{generic}
Let $K$ be a field with $F\subset K\subset E$ such that $\alpha$ is the
image of an element of $\Br_{p^m}(S_K/K)$. Then
\[
 \trdeg_F(K)\ge h+p^n(q-1)+p^{n-m}.
\]
\end{corollary}

\begin{proof}
By \eqref{classes}, the generic $T$-torsor over $E$ descends to
a finitely generated subfield of $K$, with an isomorphism defined over a
finite subextension of $E/E_0$ of degree prime to $p$. Hence,
$\trdeg_F(K)\ge\ed_p(T)=\rho(T^*)-\dim T$ by
\cite[Corollary~5.1]{LMMR}, and the inequality follows from
Lemma~\ref{lattice}.
\end{proof}

If $q=1$, then $W=X=\Gamma$, $S=L$ and $T=R_{L/F}(\Gm)/\mu_{p^m}$,
and equality holds in Lemma~\ref{lattice} by
\cite[(2.5) and Proposition~3.9]{BM} and
\cite[Corollary~5.1]{LMMR}.

\section{Specialization and descent of Brauer classes}\label{algebra-section}

\subsection{Construction and specialization}

Write $\oR$ for the residue field of a valued field $R$.
Let $K$ be a field and let $l\ge1$ be an integer. The
Henselian $(t_1,\ldots,t_l)$-adic valuation $v$ on $K((t_1))\cdots((t_l))$
has residue field $K$ and value group $\bigoplus_i\Z\,v(t_i)$. Let
$R$ be a finite extension of
$K((t_1))\cdots((t_l))$. Applying \cite[Chapter~II,
Corollary~1 to Proposition~3]{SerreLF} to the successive $t_i$-adic
valuations, we have
\begin{equation}\label{defect}
 [R:R_0]=[v(R^\times):v(R_0^\times)]\,[\oR:\bar R_0]
\end{equation}
for every field $R_0$ with $K((t_1))\cdots((t_l))\subset R_0\subset R$.

\begin{lemma}\label{valued}
Let $(R,v)$ be a valued field containing $F$ such that $v$ is trivial on $F$, and let
$O$ be the valuation ring of $v$.
\begin{enumerate}
\item We have $\trdeg_F(\oR)+\operatorname{rank}_{\Z}v(R^\times)\le\trdeg_F(R)$.
\item If $N_{\oR}$ is a field,
then $N_R$ is a field and $v$ extends to a valuation on $N_R$ with
valuation ring $N\otimes_F O$, residue field $N_{\oR}$ and value group
$v(R^\times)$.
\end{enumerate}
\end{lemma}

\begin{proof}
(1) The inequality follows from
\cite[Chapter~VI, Section~10.3, Corollary~1]{Bourbaki}.

(2) Fix an $F$-basis of $N$, and for $x\in N_R$ let $w(x)$ be the
minimum of the values of the coefficients of $x$. Then $w$ extends $v$,
as $v$ is trivial on $F$, and the elements $x$ with $w(x)\ge0$ form
$N\otimes_FO$. If $w(x)=w(y)=0$, then $x$ and $y$ have nonzero images in
the field $N_{\oR}$, so $w(xy)=0$. As $w(cx)=v(c)+w(x)$ for $c\in R$,
we have $w(xy)=w(x)+w(y)$ for all $x,y\in N_R$.
Thus, $N_R$ is a domain, hence a field, as $N_R$ is finite
over $R$. Therefore, $w$ is a valuation on $N_R$ with valuation ring
$N\otimes_FO$, residue field $N\otimes_F\oR=N_{\oR}$ and value group
$v(R^\times)$.
\end{proof}

Fix a basis $\chi_1,\ldots,\chi_r$ of $\Gamma^*$. Let
$M=E((t_1))\cdots((t_r))$ and
\[
 \beta=\alpha_M+\sum_{i=1}^r\chi_i\cup(t_i)\in\Br_{p^m}(S_M/M).
\]
For an extension $M'/M$ of degree prime to $p$, the residue field
of $M'$ is $E$ by \eqref{defect}, since $E$ is $p$-closed. The
ramification index is prime to $p$, so the $v(t_i)$ form a basis modulo
$p\,v(M'^\times)$. As $N_E$ is a field, $N_{M'}$ is an unramified
field extension of $M'$ with residue field $N_E$ by
Lemma~\ref{valued}(2). By Lemma~\ref{embed}, there is a central
simple $M$-algebra $D$ of degree $p^n$ with class $\beta$.

In the following lemma, we specialize Brauer classes that are split by an
unramified extension to the residue field.

\begin{lemma}\label{specialization}
Let $(R,v)$ be a valued field, and let $E$ be a field with
$F\subset E\subset R$ on which $v$ is trivial. We regard $E$ as a
subfield of $\oR$ and suppose that $N_{\oR}$ is a field.
Let $z_1,\ldots,z_l\in R^\times$ be elements whose values form a basis of
a subgroup of $v(R^\times)$ of finite index prime to $p$. Let $K$ be a
field with $F\subset K\subset R$, and let
$\beta\in\Br_{p^m}(S_K/K)$ be a class such that
\[
 \beta_R=\alpha_R+\psi_1\cup(z_1)+\cdots+\psi_l\cup(z_l)
\]
for some $\alpha\in\Br_{p^m}(S_E/E)$ and $\psi_1,\ldots,\psi_l\in\Gamma^*$.
\begin{enumerate}
\item There is a field $K_1$ with $\oK\subset K_1\subset\oR$ such that
$\alpha_{\oR}$ is the image of an element of
$\Br_{p^m}(S_{K_1}/K_1)$ and $\trdeg_F(K_1)\le\trdeg_F(K)$. If
$\operatorname{rank}_{\Z}v(K^\times)>r$, then
$\trdeg_F(K_1)+1\le\trdeg_F(K)$.
\item The element $\sum_i\psi_i\otimes v(z_i)$ of
$\Gamma^*\otimes v(R^\times)$ lies in the image of
$\Gamma^*\otimes v(K^\times)$.
\end{enumerate}
\end{lemma}

\begin{proof}
By Lemma~\ref{valued}(2) for $R$ and for $K$, $N_R$
and $N_K$ are fields with residue fields $N_{\oR}$ and $N_{\oK}$ and value groups $v(R^\times)$ and
$v(K^\times)$, respectively, as $N_{\oK}\subset N_{\oR}$. As $N_R/R$ is
Galois with group $W$, we identify $\Br(N_R/R)$ with $H^2(W,N_R^\times)$,
and similarly for $K$, $\oR$ and $\oK$. Then $\Br(S_K/K)$ consists of the
classes in $H^2(W,N_K^\times)$ restricting to zero on $W_0=\Gal(N_K/S_K)$.

As the index of $\bigoplus_i\Z\,v(z_i)$ in $v(R^\times)$ is prime to $p$,
there is an integer $d\equiv1$ modulo $p^m$ with
$d\,v(R^\times)\subset\bigoplus_i\Z\,v(z_i)$.
For $x\in N_R^\times$, write $d\,v(x)=\sum_ik_i\,v(z_i)$ and let
$\lambda(x)$ be the residue of the unit $x^d\prod_i z_i^{-k_i}$. The map
$\lambda\colon N_R^\times\to N_{\oR}^\times$ is a $W$-homomorphism sending
$z_i$ to $1$ and
$c\in N_E^\times$ to $c^d$.
Hence, the induced homomorphism $\lambda_*$ on $H^2(W,-)$ takes
$\beta_R$ to $d\alpha_{\oR}=\alpha_{\oR}$.

As $v(R^\times)$ is torsion-free and contains $\bigoplus_i\Z\,v(z_i)$ with
finite index, the subgroup $v(K^\times)$ is free of finite rank $s$.
Choose $a_1,\ldots,a_s\in K^\times$ whose values form a basis of
$v(K^\times)$. As $N_K^\times$ is the product of the units of the valuation ring and the free
abelian group on $a_1,\ldots,a_s$, on which $W$ acts trivially, $\beta$ is the
sum of a class $\beta_0$ with values in the units and a class in
$H^2(W,\Z)\otimes v(K^\times)=\Hom(W,\Q/\Z)\otimes v(K^\times)$, and both
are $p^m$-torsion and restrict to zero on $W_0$. As $W_0$ contains every
$u\in U$ with $u(0)=1$, the conjugates of $W_0$ generate $U$, so a
character of $W$ trivial on $W_0$ factors through $W/U=\Gamma$. Hence,
\[
 \beta=\beta_0+\sum_j\chi_j\cup(b_j)
\]
for monomials
$b_1,\ldots,b_r$ in $a_1,\ldots,a_s$. As $v$ is trivial on $N_E^\times$ and on
the units, the classes $\alpha_R$ and $(\beta_0)_R$ map to zero in
$H^2(W,v(R^\times))=\Hom(W,\Q/\Z)\otimes v(R^\times)$. Computing the image
of $\beta_R$ in two ways, we obtain
\[
 \sum_i\psi_i\otimes v(z_i)=\sum_j\chi_j\otimes v(b_j),
\]
and (2) follows.

As
$\lambda(x)=\bar x^d\in N_{\oK}^\times$ for every unit $x\in N_K$, the homomorphism induced by $\lambda$ takes
$\beta_0$ to a class $\bar\beta\in\Br_{p^m}(S_{\oK}/\oK)$. Thus, for
$K_1=\oK(\lambda(b_1),\ldots,\lambda(b_r))\subset\oR$, the class
$\lambda_*(\beta_R)=\alpha_{\oR}$ is the image of
\[
 \bar\beta_{K_1}+\sum_j\chi_j\cup(\lambda(b_j))\in\Br_{p^m}(S_{K_1}/K_1).
\]

By Lemma~\ref{valued}(1), we have $\trdeg_F(\oK)+s\le\trdeg_F(K)$.
As the $b_j$ are monomials in $a_1,\ldots,a_s$, the field $K_1$ has
transcendence degree at most $\min\{r,s\}$ over $\oK$, and both
inequalities follow.
\end{proof}

\begin{proposition}\label{pairs}
Let $M'/M$ be an extension of degree prime to $p$, let
$K_0$ be a field with $F\subset K_0\subset M'$, let $q'$ be a positive
divisor of $q$, and let $\alpha_0\in\Br(K_0)$ be a class such that
$(\alpha_0)_{M'}$ is equal to $\alpha_{M'}$ or to $\beta_{M'}$ and the index of
$\alpha_0$ over $L_{K_0}$ divides $q'$. Then
\[
 \trdeg_F(K_0)\ge h+p^n(q-q')+1.
\]
If $p^m\alpha_0=0$, then $\trdeg_F(K_0)\ge h+p^n(q-q')+p^{n-m}$.
\end{proposition}

\begin{proof}
Let $e=\ind(p^m\alpha_0)$. Since $\ind(\alpha_0)$ divides $p^rq'$ and
hence $p^n$, we have $e\mid p^{n-m}$ by \cite[Corollary~10.5]{KMRT} if
$p^m\mid\ind(\alpha_0)$, and $e=1$ otherwise. Choose $B/S_{K_0}$ of
degree $q'$ with
class $(\alpha_0)_{S_{K_0}}$, and let $C/K_0$ be the division algebra of
class $p^m\alpha_0$. The variety
$R_{S_{K_0}/K_0}(\SB(B))\times\SB(C)$ of dimension $p^n(q'-1)+e-1$
has a point over $M'$, as $(\alpha_0)_{M'}$ lies in
$\Br_{p^m}(S_{M'}/M')$. Let $K\subset M'$ be the residue field of the image
of the point. Then $\trdeg_F(K)\le\trdeg_F(K_0)+p^n(q'-1)+e-1$ and
$(\alpha_0)_K$ lies in $\Br_{p^m}(S_K/K)$. By
Lemma~\ref{specialization}(1) for $(M',v)$, the field $E$ and the class
$(\alpha_0)_K$ with $z_i=t_i$ and with $\psi_i=0$ or $\psi_i=\chi_i$, there
is a field $K_1$ with $F\subset K_1\subset E$ and
$\trdeg_F(K_1)\le\trdeg_F(K)$ such that $\alpha$ is the image of an element
of $\Br_{p^m}(S_{K_1}/K_1)$. By Corollary~\ref{generic} for $K_1$, we have
\[
 h+p^n(q-1)+p^{n-m}\le\trdeg_F(K_1)
 \le\trdeg_F(K_0)+p^n(q'-1)+e-1.
\]
The first statement follows from $e\le p^{n-m}$ and the second from $e=1$.
\end{proof}

\begin{corollary}\label{pairs-value}
Let $F_0$ be a field of characteristic $p$, let $r\ge2$ be an integer, let
$\Gamma=(\Z/p)^r$, and let $q$ be a power of $p$. Then the group
$\Gamma(q)$ over $F_0$ satisfies
\[
 \ed(\Gamma(q))=\ed_p(\Gamma(q))
 =(r-1)p^rq^2+1.
\]
\end{corollary}

\begin{proof}
The upper bound follows from Proposition~\ref{quiver}. For the lower
bound, we may replace $F_0$ by $F=N^W$ as in Section~\ref{torus-section},
with $m=n$ and $q=p^{n-r}$. Since $S_E$ splits $\alpha$,
there is a central simple $E$-algebra $A$ of degree $p^n$ with class $\alpha$
containing $L_E$ by Lemma~\ref{embed}. Let $(A_0,L')$ be a descent of $(A,L_E)$ to $K_0$. By Lemma~\ref{closed}, we may
replace $K_0$ by a finite extension in $E$ over which $L'\simeq L_{K_0}$. Thus,
$\ind([A_0]_{L_{K_0}})\mid q$ by Lemma~\ref{embed}, so $\trdeg_F(K_0)\ge h+1$
by Proposition~\ref{pairs} with $\alpha_0=[A_0]$, $M'=M$ and
$q'=q$. Hence,
$\ed_p(\Gamma(q))\ge h+1=(r-1)p^rq^2+1$, as $E$ is $p$-closed.
\end{proof}

In characteristic different from $p$, the lower bound follows from
\cite[Propositions~2.2 and~4.2]{Baek}, since $\Gamma(q)$ is the block centralizer of
\cite[Lemma~3.1]{Baek} for $m=n$ over an algebraic closure. In that
characteristic and for $q=1$, the equality was proved in
\cite[Theorem~7.1]{MerkurjevLower}.

\subsection{An index formula}

\begin{lemma}\label{formula}
Let $(R,v)$ be a Henselian valued field, and let $E\subset R$ be a
subfield on which $v$ is trivial. We regard $E$ as a subfield of
$\oR$. Let $\alpha\in\Br(E)$, let $s\ge0$, and let
$\psi_1,\ldots,\psi_s$ be unramified characters of $R$ of order $p$
such that $[\bar R_1:\oR]=p^s$ for $R_1=R(\psi_1,\ldots,\psi_s)$.
If $\tau_1,\ldots,\tau_s\in R^\times$ have values independent
modulo $p\,v(R^\times)$, then
\[
 \ind\bigl(\alpha_R+\textstyle\sum_i\psi_i\cup(\tau_i)\bigr)
 =p^s\ind(\alpha_{\bar R_1}).
\]
Moreover, the division algebra of class
$\alpha_R+\sum_i\psi_i\cup(\tau_i)$ has value group
$v(R^\times)+\sum_i\Z\,v(\tau_i)/p$ and residue division algebra of
class $\alpha_{\bar R_1}$.
\end{lemma}

\begin{proof}
As $E$ lies in the valuation ring of $R$, the division algebra of class
$\alpha_R$ is inertial with residue division algebra of class
$\alpha_{\oR}$ \cite[Theorem~2.8(b)]{JW}. The tensor product of the
cyclic algebras of classes $\psi_i\cup(\tau_i)$ is a nicely semiramified
division algebra of degree $p^s$ with residue field $\bar R_1$ and value
group $v(R^\times)+\sum_i\Z\,v(\tau_i)/p$ by \cite[Example~4.3]{JW}. The
statements follow from \cite[Theorem~5.15(a)]{JW}.
\end{proof}

\begin{corollary}\label{index}
We have $\ind(\alpha_{L_E})=q$, and $D_{M'}$ is a division algebra for
every extension $M'/M$ of degree prime to $p$.
\end{corollary}

\begin{proof}
As $S_E/L_E$ has degree $q$ and splits $\alpha$, the index of
$\alpha_{L_E}$ divides $q$. Suppose that $\ind(\alpha_{L_E})<q$, so that
$q\ge p$ and the index divides $q/p$. We apply Lemma~\ref{descent} to
the extension $L_E/E$ with $J=L$, $\ell=r$ and $q/p$ in place of $q$.
Then $\alpha$ has a descent $\alpha_0\in\Br(K_0)$ whose index over
$L_{K_0}$ divides $q/p$, and $\trdeg_F(K_0)\le(r-1)p^{r-2}q^2+1$. By
Proposition~\ref{pairs} with $q'=q/p$ and by \eqref{hdef}, we have
\[
 \trdeg_F(K_0)\ge h+p^{r-1}(p-1)q^2+1\ge(r-1)p^{r-1}q^2+1,
\]
a contradiction. By Lemma~\ref{formula} for $M'$, as $L_{M'}$ has residue field $L_E$, we have
$\ind(\beta_{M'})=p^r\ind(\alpha_{L_E})=p^n$, so $D_{M'}$ is a division
algebra.
\end{proof}

In Propositions~\ref{closure} and~\ref{rigid-two}, we identify subfields
of $D_{M'}$ by the following lemma.

\begin{lemma}\label{degree-p}
Let $M'/M$ be an extension of degree prime to $p$, let $J$ be a field
with $F\subset J\subset L$ and $[J:F]=p^j<p^r$, and let $R$ be a field
extension of $J_{M'}$ of degree $p$ such that
$\ind(\beta_R)=p^{r-j-1}q$. Then one of the following holds.
\begin{enumerate}
\item The field $R$ is isomorphic over $J_{M'}$ to $J'_{M'}$ for a
field $J'$ with $J\subset J'\subset L$ and $[J':J]=p$.
\item We have $[\oR:J_E]=p$, the algebras $L\otimes_J\oR$ and
$L\otimes_JR$ are fields, and the indices of $\alpha$ over $L\otimes_J\oR$
and of $\beta$ over $L\otimes_JR$ are $q/p$.
\item There exist a field $L_0$ with $J\subset L_0\subset L$ and
$[L:L_0]=p$, a character $\psi\in\Gamma^*$ with $L=L_0(\psi)$ and an
element $\omega\in J_E^\times$ such that the index of
$\alpha_{J_E}-\psi\cup(\omega)$ over $(L_0)_E$ is $q$.
\end{enumerate}
\end{lemma}

\begin{proof}
Choose a basis $\psi_1,\ldots,\psi_r$ of $\Gamma^*$ with
$J=F(\psi_1,\ldots,\psi_j)$, and write $\chi_k=\sum_ic_{ik}\psi_i$ with
integers $c_{ik}$, so that $\det(c_{ik})$ is prime to $p$. For
$\tau_i=\prod_kt_k^{c_{ik}}$, the classes of $v(\tau_1),\ldots,v(\tau_r)$
form a basis of $v(M'^\times)/p\,v(M'^\times)$, and
$\beta=\alpha_M+\sum_i\psi_i\cup(\tau_i)$. As the characters
$\psi_1,\ldots,\psi_j$ are trivial over $J$, we have
\begin{equation}\label{overJ}
 \beta_R=\alpha_R+\sum_{i>j}\psi_i\cup(\tau_i).
\end{equation}
Since $J_{M'}/M'$ is unramified with residue field $J_E$, we have
$[v(R^\times):v(M'^\times)]\,[\oR:J_E]=p$ by \eqref{defect}.

Suppose that $v(R^\times)=v(M'^\times)$. Then $[\oR:J_E]=p$. If
$L\otimes_J\oR$ is not a field, then $\oR\simeq J'_E$ over $J_E$ for some
$J\subset J'\subset L$ with $[J':J]=p$, as $L_E/J_E$ is normal, and (1)
holds by lifting the separable residue extension. Otherwise,
$L\otimes_JR$ is an unramified field extension of $R$ with residue field
$L\otimes_J\oR$, and the values of the $\tau_i$ for $i>j$ remain
independent modulo $p\,v(R^\times)$. By Lemma~\ref{formula} applied to
\eqref{overJ} over $R$ and then over $L\otimes_JR$, we have
\[
 p^{r-j-1}q=p^{r-j}\ind(\alpha_{L\otimes_J\oR}),\qquad
 \ind(\beta_{L\otimes_J R})=\ind(\alpha_{L\otimes_J\oR}),
\]
so (2) holds.

Suppose that $[v(R^\times):v(M'^\times)]=p$. Then $\oR=J_E$ and
$p\,v(R^\times)\subset v(M'^\times)$, so the map induced by $M'\subset R$
from $v(M'^\times)/p\,v(M'^\times)$ to $v(R^\times)/p\,v(R^\times)$ has
kernel $p\,v(R^\times)/p\,v(M'^\times)$ of order $p$. If the kernel
is not contained in the span of the classes of $v(\tau_i)$ for $i>j$,
then the classes remain independent in $v(R^\times)/p\,v(R^\times)$, and
$\ind(\beta_R)=p^{r-j}q$ by Lemma~\ref{formula}, \eqref{overJ} and
Corollary~\ref{index}, a contradiction. Thus, after a change of basis
fixing $\psi_1,\ldots,\psi_j$ and the corresponding change of the $\tau_i$,
we may assume that the class of
$v(\tau_{j+1})$ spans the kernel. Choose $x\in R^\times$ with
$p\,v(x)=v(\tau_{j+1})$, and let $\omega\in J_E^\times$ be the residue
of $x^p/\tau_{j+1}$. By Hensel's lemma, the element
$x^p/(\omega\tau_{j+1})$ with residue $1$ is a norm from the unramified
extension $R(\psi_{j+1})$ of $R$, since the trace of the residue field extension is surjective. Hence,
$\psi_{j+1}\cup(\tau_{j+1})=-\psi_{j+1}\cup(\omega)$ in $\Br(R)$, as
$p\psi_{j+1}=0$. By \eqref{overJ}, we have
\[
 \beta_R=\alpha'_R+\sum_{i>j+1}\psi_i\cup(\tau_i)\qquad\text{for }
 \alpha'=\alpha_{J_E}-\psi_{j+1}\cup(\omega).
\]
Let $L_0=J(\psi_{j+2},\ldots,\psi_r)$. The classes of $v(\tau_i)$ with
$i>j+1$ are independent in $v(R^\times)/p\,v(R^\times)$, and
$\oR(\psi_{j+2},\ldots,\psi_r)=(L_0)_E$. By Lemma~\ref{formula}, we have
$p^{r-j-1}q=\ind(\beta_R)=p^{r-j-1}\ind(\alpha'_{(L_0)_E})$, so (3) holds
with $\psi=\psi_{j+1}$.
\end{proof}

\section{Galois subfields over \texorpdfstring{$p$}{p}-closed fields}
\label{lower-section}

We continue to use the notation of
Sections~\ref{torus-section}--\ref{algebra-section}.

\begin{proposition}\label{recover}
Let $M'/M$ be an extension of degree prime to $p$, and let
$A/K_0$ be a descent of $D_{M'}$.
Let $\wM$ be a $p$-closure of $M'$ and $K$ the algebraic closure of
$K_0$ in $\wM$. Then $\wM$ is a $p$-closure of $M$,
$K$ is $p$-closed, and $A_K$ is a division algebra.
\begin{enumerate}
\item If $L'\otimes_K\wM\simeq L_{\wM}$ for a subfield $L'$ of $A_K$, then
$L_{K_1}$ embeds in $A_{K_1}$ for some finite extension $K_1/K_0$ in $K$. If
moreover $p^m[A]=0$, then
\[
 \trdeg_F(K_0)\ge h+p^{n-m}.
\]
\item Suppose that every cyclic subfield of $D_{\wM}$ of degree $p$ is
isomorphic to $J_{\wM}$ for some $J\subset L$. Then
$L'\otimes_K\wM\simeq L_{\wM}$ for every $\Gamma$-Galois subfield $L'$ of
$A_K$.
\end{enumerate}
\end{proposition}

\begin{proof}
As $[M':M]$ is prime to $p$, $\wM$ is a $p$-closure of $M$. By
Corollary~\ref{index} for the finite subextensions of $\wM/M$, the algebra
$A_{\wM}\simeq D_{\wM}$ is a division algebra, hence so is $A_K$. By
Section~\ref{algebra-section}, $L_{M_1}$ is a field for every finite
subextension $M_1/M$ of $\wM/M$, so $L_{\wM}$ is a field. By Lemma~\ref{closed}, $K$ is $p$-closed.

(1) By Lemma~\ref{closed} for the finite \'etale $K$-scheme
$\operatorname{Isom}_K(L',L_K)$, the isomorphism $L'\otimes_K\wM\simeq L_{\wM}$
is defined over $K$, so $L'\simeq L_K$. The embedding of $L_K$
in $A_K$ is defined over a finite extension $K_1/K_0$ in $K$. Since
$\ind([A]_{L_{K_1}})\mid q$ by Lemma~\ref{embed}, if $p^m[A]=0$, then
$\trdeg_F(K_0)=\trdeg_F(K_1)\ge h+p^{n-m}$ by
Proposition~\ref{pairs} for the class $[A]_{K_1}$, with $M'K_1$ in place
of $M'$ and $q'=q$.

(2) As $A_{\wM}$ is a division algebra, the Galois $\Gamma$-algebra
$L'\otimes_K\wM$ is a field generated by cyclic subfields of $D_{\wM}$ of
degree $p$. Hence, $L'\otimes_K\wM$ embeds in $L_{\wM}$ by the hypothesis
and Section~\ref{torus-section}, and both fields have degree $p^r$.
\end{proof}

In the rest of Section~\ref{lower-section}, we assume that $(p,m)\ne(2,1)$,
so that $h=(r-1)p^rq^2$.

\subsection{Subfields of degree \texorpdfstring{$p$}{p}}

To apply Proposition~\ref{recover}(2), we identify the subfields of degree
$p$ in $D_{\wM}$ for a $p$-closure $\wM$ of $M$.

\begin{lemma}\label{inseparable-descent}
Let $E'/E$ be a purely inseparable field extension of degree $p$. Then
$\ind(\alpha_{L_{E'}})=q$.
\end{lemma}

\begin{proof}
Write $E'=E(y)$ with $b=y^p\in E\setminus E^p$, so that $F$ has
characteristic $p$ and $L_{E'}$ is a field. Suppose that
$\ind(\alpha_{L_{E'}})\ne q$. As $\ind(\alpha_{L_E})=q$ by
Corollary~\ref{index}, we have $q\ge p$, and $\ind(\alpha_{L_{E'}})$
divides $q/p$. By Proposition~\ref{quiver} with $\ell=r$ and $q/p$ in
place of $q$ and by \cite[Part~I, Example~5.4]{GMS}, there is a
versal $\Gamma(q/p)$-torsor over a smooth affine variety $Y$ of dimension
$d=(r-1)p^{r-2}q^2+1$. Let $B$ be the associated Azumaya $Y$-algebra with
Galois $\Gamma$-subalgebra $S'$. The $Y$-scheme
$I=\operatorname{Isom}_\Gamma(S',L_Y)$ is finite \'etale over $Y$, and
$L_I$ embeds in $B_I$.

By Lemma~\ref{embed}, there is a central simple $E'$-algebra $A$ of
degree $p^{r-1}q$ with class $\alpha_{E'}$ containing $L_{E'}$, and
$(A,L_{E'})$ is a pair of type $(\Gamma,q/p)$. As $E'$ is infinite, by
versality there are a point $z\in Y(E')$ and a $\Gamma$-equivariant
isomorphism $(B_z,S'_z)\simeq(A,L_{E'})$. The restriction
$S'_z\simeq L_{E'}$ of the isomorphism is a point $x\in I(E')$ over $z$.
As $b\notin E^p$, we have $K\otimes_{F(b)}F(y)=K(y)$ for every field $K$
with $F(b)\subset K\subset E$, so $x$ corresponds to an $E$-point of the
Weil restriction $R_{F(y)/F(b)}(I_{F(y)})$, which is smooth of dimension
$pd$ \cite[Section~2.2]{ConradPrasad}. Let $K_0\subset E$ be the residue
field of the image of the $E$-point. Then $F(b)\subset K_0$,
$\trdeg_F(K_0)\le pd+1$, and $x$ comes from a point $x_0\in I(K_0(y))$.
The fiber $B_{x_0}$ is a central simple $K_0(y)$-algebra of degree
$p^{r-1}q$ containing $L_{K_0(y)}$ with $(B_{x_0})_{E'}\simeq A$, so the
index of $[B_{x_0}]$ over $L_{K_0(y)}$ divides $q/p$ by Lemma~\ref{embed}.

As $K_0(y)/K_0$ is purely inseparable, we have
$[B_{x_0}]=(\alpha_0)_{K_0(y)}$ for some $\alpha_0\in\Br(K_0)$
\cite[Chapter~6, Exercise~5]{GS}. Then
$\alpha_{E'}=[A]=(\alpha_0)_{E'}$, so $E'$ splits $\alpha-(\alpha_0)_E$.
Hence, $\alpha-(\alpha_0)_E=\psi_c\cup(b)$ for some $c\in E$ by
\cite[Theorem~9.1.1]{GS} and Artin--Schreier theory. Let
$K_1=K_0(c)$ and $\alpha_1=(\alpha_0)_{K_1}+\psi_c\cup(b)$, so that
$(\alpha_1)_E=\alpha$. As $\psi_c\cup(b)$ vanishes over $K_1(y)$, the
index of $\alpha_1$ over $L_{K_1(y)}$ divides $q/p$, and the index of
$\alpha_1$ over $L_{K_1}$ divides $q$, as $[L_{K_1(y)}:L_{K_1}]=p$. By
Proposition~\ref{pairs} for the class $\alpha_1$ with $M'=M$ and $q'=q$, we obtain
\[
 h+1\le\trdeg_F(K_1)\le pd+2=h/p+p+2,
\]
a contradiction, as $h\ge p^4$.
\end{proof}

\begin{proposition}\label{closure}
Let $\wM$ be a $p$-closure of $M$. If $p=r=2$ and $q\ge2$, assume that the
central simple $E$-algebra of degree $2^n$ with class $\alpha$ contains no
$(\Z/2)^3$-Galois subfield. Then every subfield of $D_{\wM}$ of degree $p$
is isomorphic to $J_{\wM}$ for some $J\subset L$.
\end{proposition}

\begin{proof}
Let $\wM(u)$ be a subfield of $D_{\wM}$ of degree $p$. Choose a finite
subextension $M'/M$ of $\wM/M$ such that $u\in D_{M'}$ and the minimal
polynomial of $u$ over $\wM$ has coefficients in $M'$. Then $R=M'(u)$ is
a subfield of $D_{M'}$ of degree $p$, so $\ind(\beta_R)=p^{r-1}q$ by
Corollary~\ref{index} and Lemma~\ref{embed}. We apply Lemma~\ref{degree-p}
to $R$ with $J=F$. In case~(1), $R_{\wM}=\wM(u)$ is isomorphic
to $J'_{\wM}$ for some $J'\subset L$. We show that cases~(2) and~(3) do not
occur. If $F\subset K_0\subset E$ and $\alpha$ is the image of a class in
$\Br(K_0)$ of index dividing $q$ over $L_{K_0}$, then
$\trdeg_F(K_0)\ge h+1$ by Proposition~\ref{pairs} with $M'=M$ and $q'=q$.

In case~(2), we have $[\oR:E]=p$, and the index of $\alpha$ over the
field $L_{\oR}$ is $q/p$, so that $q\ge p$. By Lemma~\ref{inseparable-descent}, the
extension $\oR/E$ is not purely inseparable, hence is separable and
cyclic, as $E$ is $p$-closed. Thus, the field $L_{\oR}=L_E\otimes_E\oR$
is Galois over $E$ with group $\Gamma\times\Z/p$. By Lemma~\ref{descent}
applied to $L_{\oR}/E$ with $J=L$, $\ell=r+1$ and $q/p$ in place of $q$,
there is a field $K_0$ with $F\subset K_0\subset E$ and
$\trdeg_F(K_0)\le rp^{r-1}q^2+1$ such that $\alpha$ is the image of a
class in $\Br(K_0)$ of index dividing $[L_{\oR}:L_E]\,q/p=q$ over
$L_{K_0}$. Hence, $(r-1)p^rq^2\le rp^{r-1}q^2$, that is,
$(p-1)(r-1)\le1$, so $p=r=2$. Then $L_{\oR}/E$ is Galois with group
$(\Z/2)^3$, and as $[L_{\oR}:E]\,q/2=2^n$, the field $L_{\oR}$ embeds in
the central simple $E$-algebra of degree $2^n$ with class $\alpha$ by
Lemma~\ref{embed}, which contradicts the assumption.

In case~(3), let $L_0$, $\psi$ and $\omega\in E^\times$ be as in
Lemma~\ref{degree-p}(3), so that $\alpha'=\alpha-\psi\cup(\omega)$ has
index $q$ over $(L_0)_E$. By Lemma~\ref{descent} applied to $(L_0)_E/E$ with
group $\Gal(L_0/F)$, $J=L_0$ and $\ell=r$, there is a field $K_0$ with
$F\subset K_0\subset E$ and $\trdeg_F(K_0)\le(r-1)p^{r-1}q^2+1=h/p+1$
such that $\alpha'$ is the image of a class $\alpha_0\in\Br(K_0)$ of
index dividing $q$ over $(L_0)_{K_0}$. As $\psi$ is trivial over $L$, the
class $\alpha_1=(\alpha_0)_{K_0(\omega)}+\psi\cup(\omega)$ has index
dividing $q$ over $L_{K_0(\omega)}$, and $(\alpha_1)_E=\alpha$, a
contradiction, as $\trdeg_F(K_0(\omega))\le h/p+2<h+1$.
\end{proof}

\subsection{The lower bounds}\label{lower-choice}

Let $p=2$ and $n\ge3$. Over a field $F_0$, we first take $r=2$. Then
$q=2^{n-2}\ge2$, so Proposition~\ref{closure} requires the assumption on
$(\Z/2)^3$-Galois subfields. Let $Q$ be a Sylow $2$-subgroup of the
symmetric group on $\{1,\ldots,q\}$. As $q$ is a power of $2$, the group
$Q$ contains a cycle of length $q$.
Then $W$ is a
Sylow $2$-subgroup of the group $W'$ defined as $W$ with the symmetric
group in place of $Q$. Let
$P=\Gm^X/\mu_{2^m}$ and $G=P\rtimes W$ be as in Section~\ref{monomial}.
Take $V_1$ to be the regular representation of $W$, and let
$V_2=F_0^\Lambda$ for a finite $W$-invariant generating set $\Lambda$ of
$P^*$, with $P$ acting through the homomorphism $P\to\Gm^\Lambda$ given by
$\Lambda$ and $W$ permuting the coordinates. The $W$-action on $V_1$ is generically
free, and the $P$-action on $V_2$ is generically free as $\Lambda$
generates $P^*$. As $P$ acts trivially on
$V_1$, the stabilizers of the points of a nonempty open subset of
$V_1\oplus V_2$ lie in $P$, hence are trivial. Thus, $V_1\oplus V_2$
contains a versal $G$-torsor $V_0\to Z$ by \cite[Part~I, Example~5.4]{GMS}. Let $\xi_0$ be the generic fiber of $V_0\to Z$ over
$E_0=F_0(Z)$ and $A_0=A_{\xi_0}$.

Let $N=F_0(V_1)$, $F=N^W$, and define $L,S,T$ as in
Section~\ref{torus-section}. Over $F$, the generic fiber of
$Z\dashrightarrow V_1/W$, with function field $E_0$, is birational to the
quotient of the $N/F$-twist of $V_2$ by the $N/F$-twist $T$ of $P$, hence
to $T'/T$, where the $N/F$-twist $T'$ of $\Gm^\Lambda\subset V_2$ is a
quasi-split torus split by $N$ containing $T$. The
generic fiber of $T'\to T'/T$ maps to $\xi_0$ under Lemma~\ref{twist}, with
associated $W$-torsor $N_{E_0}$ and \'etale algebra $S_{E_0}$. Thus, $[A_0]$
corresponds to the generic $T$-torsor under \eqref{classes}. Take $E$ to be
a $2$-closure of $E_0$ and $\alpha=[(A_0)_E]$.

\begin{lemma}\label{versal}
Let $K$ be a $2$-closed field containing $F_0$ and let $B$ be a central
division $K$-algebra of degree $2^n$ and exponent dividing $2^m$.
If $(A_0)_E$ contains a $(\Z/2)^3$-Galois subfield, then so does $B$.
\end{lemma}

\begin{proof}
By Lemma~\ref{subfields}, $B$ contains a $\Gamma$-Galois subfield $L'$.
Let $S'\subset B$ be a separable maximal subfield containing $L'$.
Restriction to $L'$ divides $\Hom_K(S',K_\sep)$ into blocks of size
$[S':L']=q$, which $\Gal(K_\sep/K)$ permutes through
$\Gal(L'/K)\simeq\Gamma$. Thus, $S'\simeq K_{\eta'}$
for some $\eta'\in H^1(K,W')$, and $\eta'$ comes from some
$\eta\in H^1(K,W)$, since $K$ is $2$-closed and $W$ is a Sylow $2$-subgroup of $W'$. Hence,
$S'\simeq K_\eta$. Since $S'$ splits $B$ and $2^m[B]=0$, we have
$B\simeq A_\xi$ for some $\xi\in H^1(K,G)$ by Lemma~\ref{twist}.
As $E$ is a $2$-closure of $E_0$, the algebra $(A_0)_{E_1}$ contains a
$(\Z/2)^3$-Galois subfield for some subextension $E_1/E_0$ of $E/E_0$ of
odd degree. By
Lemma~\ref{specialize-subfield} for $V_0\to Z$ and $\xi$, the algebra
$B_{K'}$ contains such a subfield for an extension $K'/K$ of odd degree,
and $K'=K$.
\end{proof}

For the lower bound over $F_0$, we choose $r$ and $Q$ as
follows. If $p$ is odd or $n=2$, we take
$r=2$ and $Q$ cyclic of order $q$. If $p=2$ and $n\ge3$, we take $r=2$
and the Sylow~$2$-subgroup $Q$ above if the algebra $(A_0)_E$ of the construction with
$r=2$ contains no $(\Z/2)^3$-Galois subfield, and
otherwise $r=3$, $q=2^{n-3}$ and $Q$ cyclic of order $q$. In each case,
we take $F=N^W$ as in Section~\ref{torus-section}.

\begin{proposition}\label{lower}
Suppose that $(p,m)\ne(2,1)$ and take $r$ and $Q$ as above. Let
$A/K_0$ be a descent as in Proposition~\ref{recover} with $p^m[A]=0$.
Then $L_{K_1}$ embeds in $A_{K_1}$ for some finite extension $K_1/K_0$
in $K$, and
\[
 \trdeg_F(K_0)\ge p^{2n-2}+p^{n-m}.
\]
\end{proposition}

\begin{proof}
If $p=r=2$ and $q\ge2$, then the assumption of
Proposition~\ref{closure} holds by the choice of $r$. The algebra
$A_K$ contains a $\Gamma$-Galois subfield $L'$
by Lemma~\ref{subfields} if $r=2$ and by Lemma~\ref{versal} and the
choice of $r$ if $r=3$.
By Propositions~\ref{recover}(2) and~\ref{closure}, we have
$L'\otimes_K\wM\simeq L_{\wM}$. The embedding and the lower bound on $\trdeg_F(K_0)$
follow from Proposition~\ref{recover}(1), as $h=p^{2n-2}$.
\end{proof}

\section{Algebras of exponent dividing \texorpdfstring{$2$}{2}}\label{exp-two}

Let $\Gamma=(\Z/2)^r$ with $r\ge2$ and let $U$ be a permutation
group of a nonempty finite set $X_1$. The group $W=U\times\Gamma$
acts faithfully on $X=\Gamma\times X_1$ by
\[
 u(\gamma,i)=(\gamma,u(i)),\qquad
 \delta(\gamma,i)=(\gamma+\delta,i)
\]
for $u\in U$, $\delta\in\Gamma$ and $(\gamma,i)\in X$. Let $P=\Gm^X/\mu_2$ and
$G=P\rtimes W$ be as in Section~\ref{monomial}. For
a field extension $K/F$ and $\eta\in H^1(K,W)$, we have
$K_\eta\simeq L'\otimes_KK'$ for the \'etale $K$-algebras $L'$ and $K'$
corresponding to the twists of $\Gamma$ and $X_1$ by $\eta$.

\begin{lemma}[cf.\ {\cite[Remark~3.10]{BM}}]\label{even}
Let $\gamma_1,\ldots,\gamma_r$ be a basis of $\Gamma$. Then the vectors
$e_\gamma+e_{\gamma+g}$ for $\gamma\in\Gamma$ and
$g\in\{\gamma_1,\ldots,\gamma_r,\gamma_1+\gamma_2\}$ generate the lattice
of vectors in $\Z^\Gamma$ with even coordinate sum.
\end{lemma}

\begin{proof}
For $\gamma\in\Gamma$, we have
$(\gamma+\gamma_1)+(\gamma_1+\gamma_2)=\gamma+\gamma_2$, so the lattice
generated by the vectors $e_\gamma+e_{\gamma+g}$ contains
\[
 2e_\gamma=(e_\gamma+e_{\gamma+\gamma_1})+(e_\gamma+e_{\gamma+\gamma_2})
 -(e_{\gamma+\gamma_1}+e_{\gamma+\gamma_2}).
\]
Hence, the lattice contains
$e_\gamma-e_{\gamma+g}=(e_\gamma+e_{\gamma+g})-2e_{\gamma+g}$ for all
$\gamma$ and $g$ and therefore $e_\gamma-e_{\gamma'}$ for all
$\gamma,\gamma'\in\Gamma$, as $\gamma_1,\ldots,\gamma_r$ generate $\Gamma$.
The vectors $2e_\gamma$ and $e_\gamma-e_{\gamma'}$ generate the lattice of
vectors in $\Z^\Gamma$ with even coordinate sum.
\end{proof}

\begin{lemma}\label{free}
Let $\Sigma$ be a nonempty $U$-stable set of $2$-element subsets of $X_1$
such that the vectors $e_i-e_{i'}$ for $\{i,i'\}\in\Sigma$ generate the
lattice of vectors in $\Z^{X_1}$ with zero coordinate sum. Then
\[
 \ed(G)\le(r-1)2^{r-1}|X_1|+2^r|\Sigma|.
\]
\end{lemma}

\begin{proof}
Choose a basis $\gamma_1,\ldots,\gamma_r$ of $\Gamma$. Let $\Lambda_1\subset P^*$ and $\Lambda_2\subset P^*$ be the sets of
vectors
\[
 e_{(\gamma,i)}+e_{(\gamma+g,i)}\qquad\text{and}\qquad e_{(\gamma,i)}+e_{(\gamma,i')},
\]
respectively, with $\gamma\in\Gamma$,
$i\in X_1$, $g\in\{\gamma_1,\ldots,\gamma_r,\gamma_1+\gamma_2\}$ and
$\{i,i'\}\in\Sigma$. As $\gamma_1,\ldots,\gamma_r,\gamma_1+\gamma_2$ are distinct and nonzero, the
$W$-invariant set $\Lambda=\Lambda_1\cup\Lambda_2$
has $(r+1)2^{r-1}|X_1|+2^r|\Sigma|$ elements.

By Lemma~\ref{even}, the lattice generated by $\Lambda_1$ contains
$2e_x$ for every $x\in X$ and $e_x-e_{x'}$ for all
$x,x'\in\Gamma\times\{i\}$ and $i\in X_1$. Hence, the lattice generated by
$\Lambda$ contains
$e_{(\gamma,i)}-e_{(\gamma,i')}=(e_{(\gamma,i)}+e_{(\gamma,i')})-2e_{(\gamma,i')}$
for $\gamma\in\Gamma$ and $\{i,i'\}\in\Sigma$ and therefore for all
$i,i'\in X_1$ by the assumption on $\Sigma$. Thus, the lattice contains $2e_x$
and $e_x-e_{x'}$ for all $x,x'\in X$.
As $P^*$ consists of the vectors in $\Z^X$ with even coordinate sum,
$\Lambda$ generates $P^*$.

Let $\nu\colon\Z[\Lambda]\to P^*$ be the natural homomorphism. For
$i\in X_1$ and $g\in\{\gamma_1,\gamma_2\}$, the sum in $\Z[\Lambda]$ of the $2^{r-1}$ elements
$e_{(\gamma,i)}+e_{(\gamma+g,i)}$ of $\Lambda_1$
maps to $\sum_{\gamma\in\Gamma}e_{(\gamma,i)}$. The differences of the
two sums, for $i\in X_1$, span a copy of $\Z[X_1]$ in $\Ker(\nu)$
with trivial $\Gamma$-action. As $\Lambda_1$ generates a lattice
containing every $2e_x$, the image of $\Ker(\nu)$ under the projection
onto $\Z[\Lambda_2]$ contains $2\Z[\Lambda_2]$. Hence, if
$u\delta$ with $u\in U$ and $\delta\in\Gamma$ acts trivially on $\Ker(\nu)$, then
$u=1$ by the action on $\Z[X_1]$, and $\delta=0$ by the action on
$2\Z[\Lambda_2]$, as $\Gamma$ acts freely on the nonempty set
$\Lambda_2$. Let $P$ act on $F^\Lambda$ through
the homomorphism $P\to\Gm^\Lambda$ given by $\Lambda$, and let
$W$ permute the coordinates. As $\Lambda$ generates
$P^*$ and $W$
acts faithfully on $\Ker(\nu)$, $G$ acts generically freely on $F^\Lambda$ by
\cite[Lemma~3.3]{MRN}. Hence,
$\ed(G)\le|\Lambda|-2^r|X_1|=(r-1)2^{r-1}|X_1|+2^r|\Sigma|$ by \eqref{free-bound}.
\end{proof}

\begin{proposition}[cf.\ {\cite[Corollary~4.4]{BaekInv}}]\label{structure}
Let $K$ be a field, let $\alpha\in\Br_2(K)$, and let $L'/K$ be a Galois
field extension with group $(\Z/2)^2$. Then there is a separable field
extension $K'/K$ of degree $\ind(\alpha_{L'})$ such that
$L'\otimes_KK'$ is a field splitting $\alpha$. In particular, if $K$ is
$2$-closed, then every central division $K$-algebra of degree $2^n\ge4$
and exponent $2$ has a maximal subfield $L'\otimes_KK'$ with $L'/K$
biquadratic and $K'/K$ separable of degree $2^{n-2}$.
\end{proposition}

\begin{proof}
Let $d=\ind(\alpha_{L'})$. By Lemma~\ref{embed}, there is a central
simple $K$-algebra $A$ of degree $4d$ with class $\alpha$ containing
$L'$. The centralizer of $L'$ in $A$ has degree $d$ and class
$\alpha_{L'}$, hence is a division algebra.
Let $L_1$ and $L_2$ be distinct quadratic subfields of $L'$, so that
$L'=L_1L_2$. Since $2\alpha=0$, the nontrivial element of $\Gal(L'/L_2)$
extends to an involution of the first kind on $A$
\cite[Theorems~3.1 and~4.14]{KMRT}.
The restriction of the involution to the centralizer $A_1$ of $L_1$ in
$A$ is unitary, with fixed field $K$ in the center $L_1$. The field $L_2$ is separable
over $K$ and consists of symmetric elements of $A_1$, hence is
neat \cite[Example~5.1]{BGT}.
By \cite[Theorem~6.10]{BGT}, there is an \'etale $K$-subalgebra
$K'\subset A_1$ centralizing $L_2$ and linearly disjoint from $L_2$
such that $L_2K'$ consists of symmetric elements and
$[L_2K':K]=\deg A_1=2d$, as the involution on $A_1$ is unitary.
Thus, $[K':K]=d$. As $K'$ centralizes $L_1$
and $L_2$, the algebras $K'$ and $L'K'$ lie in the centralizer of $L'$ in
$A$, so both are fields.
The involution fixes $L_2K'$ pointwise and acts nontrivially on
$L_1$, so $L_1\cap L_2K'=K$. Hence, $L'K'$ has degree $4d$ over $K$,
and $L'\otimes_KK'\simeq L'K'$ is a maximal subfield of $A$, which
splits $\alpha$. For the last statement, let $A$ be such an algebra,
let $\alpha=[A]$, and let $L'$ be a biquadratic subfield of $A$
(Lemma~\ref{subfields}). By Lemma~\ref{embed}, we have
$\ind(\alpha_{L'})=2^{n-2}$, so we may apply the preceding argument to $A$.
\end{proof}

\begin{proposition}\label{upper-two}
If the characteristic of $F$ is $2$ and $n\ge3$, then
\[
 \ed_2(\Alg(2^n,2))\le2^{2n-4}+2^{n-1}
 \quad\text{and}\quad\ed(\Alg(8,2))\le8.
\]
\end{proposition}

\begin{proof}
Let $r=2$ and $q=2^{n-2}$, and let $U$ be the
stabilizer, in the symmetric group on a $q$-element set $X_1$, of a
partition of $X_1$ into two parts of size $q/2$. The set $\Sigma$ of the
$q^2/4$ pairs with one element in each part is $U$-stable, and
the vectors $e_i-e_{i'}$ for $\{i,i'\}\in\Sigma$ generate the lattice of
vectors in $\Z^{X_1}$ with zero coordinate sum.
Hence, $\ed(G)\le2q+q^2=2^{2n-4}+2^{n-1}$ by Lemma~\ref{free}.

For $n=3$, the action of $W=(\Z/2)^3$ on $X$ is simply transitive, so
the algebras $K_\eta$ are the tensor products of three quadratic \'etale
$K$-algebras. Every algebra $A\in\Alg(8,2)(K)$ contains such a tensor
product as a maximal \'etale subalgebra
\cite[Corollary~7.7]{BGT}. For division algebras, the result is due to
Rowen \cite[Theorem~1]{Rowen}. Thus, $A\simeq A_\xi$ for a $G$-torsor $\xi$
by Lemma~\ref{twist}, and $\ed(\Alg(8,2))\le\ed(G)\le8$.

For $n\ge4$, we use induction on $n$. If $A\in\Alg(2^n,2)(K)$ is a
matrix algebra $M_2(B)$, we apply the induction hypothesis to
$B\in\Alg(2^{n-1},2)(K)$. Otherwise, $A$ remains a division
algebra over a $2$-closure $\wK$ of $K$. By Proposition~\ref{structure},
$A_{\wK}$ has a maximal subfield $L'\otimes_{\wK}K'$ with $L'/\wK$
biquadratic and $K'/\wK$ separable of degree $q$. As $\wK$ is $2$-closed, $K'$ contains a
quadratic subfield (Section~\ref{brauer-section}), which defines a partition of
$\Hom_{\wK}(K',\wK_\sep)$ into two parts of size $q/2$. The Galois
action on $\Hom_{\wK}(K',\wK_\sep)$ preserves the partition, so $K'$
corresponds to the twist of $X_1$ by an element of $H^1(\wK,U)$, and
$A_{\wK}\simeq A_\xi$ for a $G$-torsor $\xi$ by Lemma~\ref{twist}. As $\xi$ and the isomorphism are
defined over a finite subextension of $\wK/K$, which has odd degree, we
have $\ed_2^{\Alg(2^n,2)}(A)\le\ed(G)$.
\end{proof}

\begin{lemma}\label{present}
Let $L/F$ be a Galois field extension with group $\Gamma$, and let $F'$ be
a field with $F\subset F'\subset L$ and $[L:F']=2^\ell\ge4$. Let $K/F$ be a field extension such that $L_K$ is a field, let $K'$ be a
finite \'etale $F'_K$-algebra of degree $d$, and let $\Sigma$ be a set of
$2$-element subsets of $X_1=\Hom_K(K',K_\sep)$ stable under
$\Gal(K_\sep/K)$ and satisfying the assumption of Lemma~\ref{free}. Let
$\alpha\in\Br_2(L\otimes_{F'}K'/K)$. Then there exist a field $K_0$
with $F\subset K_0\subset K$ and a class $\alpha_0\in\Br_2(K_0)$ such
that $(\alpha_0)_K=\alpha$, the index of $\alpha_0$ over $L_{K_0}$
divides $d$, and
\[
 \trdeg_F(K_0)\le(\ell-1)2^{\ell-1}|X_1|+2^\ell|\Sigma|.
\]
\end{lemma}

\begin{proof}
Let $U$ be the image of $\Gal(K_\sep/K)$ in the symmetric group
on $X_1$, and choose a field $J\subset L$ with $L=J\otimes_FF'$. We use
the notation at the beginning of the section with $\Gal(J/F)\simeq(\Z/2)^\ell$
in place of $\Gamma$. The Galois extension $J_K/K$ and the Galois action on
$X_1$ define $\eta\in H^1(K,W)$ with
$K_\eta\simeq J\otimes_FK'=L\otimes_{F'}K'$, so $\alpha=[A_\xi]$ for
some $\xi$ over $\eta$ by Lemma~\ref{twist}. By Lemma~\ref{free}, the
torsor $\xi$ has a descent $\xi_0$ to a field $K_0$ with
$\trdeg_F(K_0)\le(\ell-1)2^{\ell-1}|X_1|+2^\ell|\Sigma|$. By
Lemma~\ref{twist}, $\alpha_0=[A_{\xi_0}]$ lies in $\Br_2(S_0/K_0)$ for
$S_0=(K_0)_{\eta_0}$, with $\eta_0$ the image of $\xi_0$. As $L_K$ embeds in
$L\otimes_{F'}K'\simeq(S_0)_K$, we may replace $K_0$ by a finite extension in $K$
such that $L_{K_0}$ embeds in $S_0$ (see the proof of Lemma~\ref{descent}).
Then $S_0$ is an \'etale
$L_{K_0}$-algebra of degree $[S_0:K_0]/[L:F]=d$ splitting
$\alpha_0$, so the index of $\alpha_0$ over the field $L_{K_0}$
divides the degree of every field factor of $S_0$, hence divides $d$.
\end{proof}

For the lower bound, we use the notation of
Sections~\ref{torus-section}--\ref{algebra-section} with $n\ge3$, $p=2$,
$m=1$, $r=3$ if $n=3$, $r=4$ if $n\ge4$, and $Q$ cyclic of order
$q=2^{n-r}$. Then $h=(r-2)2^{r-1}q^2=2^{2n-4}$. If
$n\le4$, that is, $q=1$, then $S=L$ and $T=R_{L/F}(\Gm)/\mu_2$.
We use Propositions~\ref{rigid-two} and~\ref{lower-two} in place of
Propositions~\ref{closure} and~\ref{lower}.

\begin{lemma}\label{special}
Let $n\le4$, let $F\subset J\subset L_0\subset L$ with $[L:J]\ge8$ and
$[L:L_0]=2$, and let $\psi\in\Gamma^*$ be a character with $L=L_0(\psi)$.
Let $K/F$ be a field extension such that $L_K$ is a field, and let
$\alpha\in\Br_2(L_K/K)$ be a class with $\alpha_{(L_0)_K}=\psi\cup(\omega)$
for some $\omega\in J_K^\times$. Then there exist a field $K_0$ with
$F\subset K_0\subset K$ and a class $\alpha_0\in\Br_2(L_{K_0}/K_0)$ such
that $(\alpha_0)_K=\alpha$ and $\trdeg_F(K_0)<h$.
\end{lemma}

\begin{proof}
Let $\Gamma_0=\Gal(L/J)$, and let $\delta$ be the nonzero element of
$\Gal(L/L_0)\subset\Gamma_0$. Let $T_1$ be the kernel of the norm map
$R_{L/F}(\Gm)\to R_{L_0/F}(\Gm)$. The map $t\mapsto t\delta(t)^{-1}$
identifies $R_{L/F}(\Gm)/R_{L_0/F}(\Gm)$ with $T_1$ and induces a
surjection $T\to T_1$. As the norm restricts to squaring on
$R_{J/F}(\Gm)$, the group $D_0=R_{J/F}(\mu_2)$ lies in $T_1$, and the
Kummer sequence for $D_0$ maps to the norm sequence
\[
 1\to T_1\to R_{L/F}(\Gm)\to R_{L_0/F}(\Gm)\to1.
\]
Let $H$ be the kernel of
$T\to T_1/D_0$. By naturality of connecting maps, the image
of $\alpha$ in $H^1(K,T_1)=\Br(L_K/(L_0)_K)$ is
$\alpha_{(L_0)_K}=\psi\cup(\omega)$, which corresponds to the class of
$\omega$ under the identification
$H^1(K,T_1)=((L_0)_K)^\times/\operatorname{N}_{L_K/(L_0)_K}(L_K^\times)$ given
by the norm sequence. By the Kummer sequence in the fppf topology
and Shapiro's lemma, we have $H^1(K,D_0)=J_K^\times/J_K^{\times2}$, and
the class of
$\omega$ in $H^1(K,D_0)$ maps to the image of $\alpha$ in $H^1(K,T_1)$.
As $T/H\simeq T_1/D_0$, the image of $\alpha$ in $H^1(K,T/H)$ is
trivial, and $\alpha$ is the image of a class $\xi\in H^1(K,H)$.

The kernel of $T\to T_1$ is $T_2=R_{L_0/F}(\Gm)/\mu_2$, so $H$ is an
extension of $D_0$ by $T_2$, and $\dim H=2^{r-1}$. Write $[f]$ for the
restriction of $f\in T^*\subset\Z^\Gamma$ to $H$. For $x\in\Gamma$, the
pullback along $T\to T_1$ of the coordinate indexed by $x$ is
$d_x=e_x-e_{x+\delta}$. Hence, $[d_x]$ comes from the coordinate of
$D_0$ indexed by $x+\Gamma_0$. Thus, the $[d_x]$ generate the image of
$D_0^*$, with $2[d_x]=0$ and $[d_{x+g}]=[d_x]$ for $g\in\Gamma_0$.

Choose $\gamma_1,\gamma_2\in\Gamma_0$ such that $\delta,\gamma_1,\gamma_2$ are linearly
independent, and extend $\delta,\gamma_1,\gamma_2$ by $\gamma_3,\ldots,\gamma_{r-1}$ to a
basis of $\Gamma$. Let $T_3$ be the quasi-split $F$-torus split by $L$ with
\[
 T_3^*=\bigoplus_{g\in\{\gamma_1,\,\gamma_2,\,\gamma_1+\gamma_2\}}\Z[\Gamma/\langle g,\delta\rangle]
   \oplus\bigoplus_{k=3}^{r-1}\Z[\Gamma/\langle \gamma_k\rangle]
   \oplus\Z[\Gamma/\Gamma_0].
\]
Since $[(1-\delta)(e_x+e_{x+g})]=[d_x]+[d_{x+g}]=0$ for $g\in\Gamma_0$,
there is a homomorphism of $\Gamma$-modules $\nu\colon T_3^*\to H^*$
mapping the coset of $x$ in the summand for $g$ to $[e_x+e_{x+g}]$ and
in the last summand to $[d_x]$. Restriction to $T_2$ takes
$[e_x+e_{x+g}]$ to the sum of the coordinates indexed by
$x+\langle\delta\rangle$ and $x+g+\langle\delta\rangle$. As the images of
$\gamma_1,\ldots,\gamma_{r-1}$ form a basis of
$\Gamma/\langle\delta\rangle$, restriction to $T_2$ maps the image of
$\nu$ onto $T_2^*$ by Lemma~\ref{even} for $\Gamma/\langle\delta\rangle$
in place of $\Gamma$. As the
image also contains the $[d_x]$, the homomorphism $\nu$ is surjective,
and $H$ is a subgroup of $T_3$. Since $H^1(K,T_3)=0$, $\xi$ comes from a
point of the torus $T_3/H$ by the connecting map. Over the residue field
$K_0$ of the image of the point, the point defines a class
$\alpha_0\in H^1(K_0,T)=\Br_2(L_{K_0}/K_0)$ with $(\alpha_0)_K=\alpha$.
As $[\Gamma:\Gamma_0]\le2^{r-3}$ and $h=(r-2)2^{r-1}$, we obtain
\[
 \trdeg_F(K_0)\le\dim(T_3/H)=\dim T_3-2^{r-1}
 =(2r-5)2^{r-2}+[\Gamma:\Gamma_0]<h.\qedhere
\]
\end{proof}

\begin{proposition}\label{rigid-two}
Let $M'/M$ be an algebraic extension in which every finite subextension
has odd degree. Let $F\subset J\subset L$ with $[L:J]\ge8$. If a
separable quadratic extension $R/J_{M'}$ embeds in $D_{M'}$,
then $R\simeq J'_{M'}$ over $J_{M'}$ for some $J\subset J'\subset L$
with $[J':J]=2$.
\end{proposition}

\begin{proof}
As an extension of $J_{M'}$ embedded in $D_{M'}$, the field $R$ is
defined over a finite subextension of $M'/M$, so we may assume that
$M'/M$ is finite. Since $D_{M'}$ is a division algebra by
Corollary~\ref{index}, we have $\ind(\beta_R)=[L:J]q/2$ by
Lemma~\ref{embed}. Write $[J:F]=2^j$, so that $j\le r-3\le1$. We apply
Lemma~\ref{degree-p} to $R$. In case~(1), the statement holds.
We show that cases~(2) and~(3) do not occur. If $q\ge2$, then $r=4$,
and for every field $K_0$ with
$F\subset K_0\subset M'$ and every class $\alpha_0\in\Br_2(K_0)$ of
index dividing $q$ over $L_{K_0}$ with $(\alpha_0)_{M'}$ equal to
$\alpha_{M'}$ or to $\beta_{M'}$, we have
\[
 \trdeg_F(K_0)\ge h+2^{n-1}=16q^2+8q
\]
by Proposition~\ref{pairs} with $q'=q$.

In case~(2), we have $q\ge2$, as $q/2$ is an index. Let
$R'=L\otimes_JR$ and choose a basis
$\psi_1,\ldots,\psi_4$ of $\Gamma^*$ with $J=F(\psi_1,\ldots,\psi_j)$.
Let $J_1=F(\psi_1)$, $J_2=F(\psi_2)$ and $F'=J_1J_2$. As
$R'$ is a field, the composite $R_1=R(\psi_1)$ in $R'$ has degree $4$ over
$M'$, with $R_1=R$ if $j=1$. Then $R_2=R_1(\psi_2)$ has degree $8$ over
$M'$, contains $F'_{M'}$ and satisfies $R'=L\otimes_{F'}R_2$. As
$\ind(\beta_{R'})=q/2$, by Proposition~\ref{structure} for $\beta_{R_2}$
and the biquadratic extension $R'/R_2$, there is a separable field
extension $R_3/R_2$ of degree $q/2$ such that
$R'\otimes_{R_2}R_3=L\otimes_{F'}R_3$ splits $\beta_{M'}$. Then $R_3/M'$ is
separable with $[R_3:F'_{M'}]=q$. Let $X_1=\Hom_{M'}(R_3,M'_\sep)$, so that
$|X_1|=4q$, and let $\Sigma$ be the set of pairs in $X_1$ whose elements
agree on $J_2$ but not on $J_1$, or agree on $R_1$ but not
on $J_2$. Then $\Sigma$ is stable under the Galois group. As
$[R_3:F'_{M'}]=q$ and $[R_3:R_2]=q/2$, exactly $q$ elements of $X_1$ have a
given restriction to $F'$, and exactly $q/2$ have a given restriction to
$R_2$, so $|\Sigma|=2q^2+4(q/2)^2=3q^2$.
By the first condition, the vectors $e_i-e_{i'}$ for $\{i,i'\}\in\Sigma$
generate a lattice containing $e_i-e_{i'}$ for all $i,i'\in X_1$ that
agree on $J_2$, hence for all $i,i'\in X_1$ by the second.
By Lemma~\ref{present} for $\beta_{M'}$ with $\ell=2$,
there are such $K_0$ and $\alpha_0$ with $\trdeg_F(K_0)\le12q^2+8q$, a
contradiction.

In case~(3), let $L_0$, $\psi$ and $\omega$ be as in
Lemma~\ref{degree-p}(3), so that the index of
$\alpha_{J_E}-\psi\cup(\omega)$ over $(L_0)_E$ is $q$. If $q=1$, then
$\alpha_{(L_0)_E}=\psi\cup(\omega)$, and by Lemma~\ref{special},
$\alpha$ is the image of a class in $\Br_2(L_{K_0}/K_0)$ for a field
$K_0$ with $\trdeg_F(K_0)<h$, which contradicts Corollary~\ref{generic}.
Thus, $q\ge2$, so that $r=4$. Choose a quadratic extension $F'/F$ with
$J\subset F'\subset L_0$. As
$(L_0)_E/F'_E$ is biquadratic, by Proposition~\ref{structure} for
$\alpha_{F'_E}-\psi\cup(\omega)$, there is a separable field extension
$E'/F'_E$ of degree $q$ such that $(L_0)_E\otimes_{F'_E}E'$ splits
$\alpha_{F'_E}-\psi\cup(\omega)$. Since $\psi$ is trivial over $L$, the
algebra $L_E\otimes_{F'_E}E'$ splits $\alpha$.
Let $X_1=\Hom_E(E',E_\sep)$. As $[E':F'_E]=q$, exactly $q$ elements of $X_1$
have a given restriction to $F'$, so $|X_1|=2q$, and the $q^2$ pairs in $X_1$
with distinct restrictions to $F'$ form a set $\Sigma$ stable under the Galois
group and satisfying the assumption of Lemma~\ref{free}. By
Lemma~\ref{present} for $\alpha$ with $\ell=3$, there are such $K_0$ and
$\alpha_0$ with $\trdeg_F(K_0)\le8q^2+16q$, a contradiction, as $q\ge2$.
\end{proof}

\begin{proposition}\label{lower-two}
Under the hypotheses of Proposition~\ref{recover} with $p$, $m$, $r$ and
$Q$ as above, suppose that $2[A]=0$. Then $L_{K_1}$ embeds in $A_{K_1}$
for some finite extension $K_1/K_0$ in $K$, and
\[
 \trdeg_F(K_0)\ge2^{2n-4}+2^{n-1}.
\]
\end{proposition}

\begin{proof}
As $K$ is $2$-closed, the division algebra $A_K$ has a maximal subfield
$R\otimes_KK'$ by Proposition~\ref{structure}, where $R/K$ is biquadratic and $K'/K$ is
separable of degree $2^{n-2}$. Write $R=R_1R_2$ with $R_i/K$ quadratic
and choose quadratic extensions
$K\subset K'_1\subset\cdots\subset K'_{n-2}=K'$ (Section~\ref{brauer-section}). As $R\otimes_KK'$ is a field,
$L'=RK'_{r-2}$ has degree $2^r$.

The fields $(R_i)_{\wM}$ and $(K'_i)_{\wM}$ lie in the division algebra
$A_{\wM}\simeq D_{\wM}$. By Proposition~\ref{rigid-two} for $\wM/M$ with $J=F$, the
fields $(R_1)_{\wM}$, $(R_2)_{\wM}$ and $(K'_1)_{\wM}$ are isomorphic to
subfields of $L_{\wM}$. If $r=4$, then $(K'_1)_{\wM}\simeq J_{\wM}$ for
some $J\subset L$ with $[L:J]=8$, and via the isomorphism, $(K'_2)_{\wM}$
is a separable quadratic extension of $J_{\wM}$, so $(K'_2)_{\wM}$ is
isomorphic to a subfield of $L_{\wM}$ by Proposition~\ref{rigid-two}.
As $L'=R_1R_2K'_{r-2}$, the field $L'_{\wM}$ embeds in $L_{\wM}$ by
Section~\ref{torus-section}, hence
$L'_{\wM}\simeq L_{\wM}$ as $[L':K]=2^r$, and
the statement follows from Proposition~\ref{recover}(1), as
$h=2^{2n-4}$.
\end{proof}

\section{Proofs of \texorpdfstring{Theorem~\ref{main} and
Corollary~\ref{values}}{Theorem 1.1 and Corollary 1.2}}\label{proof-section}

\begin{proof}[Proof of Theorem~\ref{main}]
The case $(p,n,m)=(2,2,1)$ follows from Remark~\ref{four-two} below, so
we may assume that $n\ge3$ if $(p,m)=(2,1)$. If $(p,m)\ne(2,1)$, the upper bound
follows from $\ed_p(\PGL(p^n))\le p^{2n-2}+1$ \cite[Theorem~1.2]{Ruozzi}
(see also Section~\ref{pairs-section}) and \cite[Lemma~7.1]{BM}. If
$(p,m)=(2,1)$, it follows from Proposition~\ref{upper-two}.

For the lower bound, let $F_0$ be the given base field and take $r$ and
$Q$ as in Section~\ref{lower-choice} if $(p,m)\ne(2,1)$ and as in
Section~\ref{exp-two} if $(p,m)=(2,1)$. Let $F=N^W$ and
$D\in\Alg(p^n,p^m)(M)$ be as in Sections~\ref{torus-section}
and~\ref{algebra-section}. Let $M'/M$ be an extension of degree prime to $p$
and let $A/K_0$ be a descent of $D_{M'}$ with $p^m[A]=0$. Then
$\trdeg_F(K_0)$ is at least the stated value by Proposition~\ref{lower}
if $(p,m)\ne(2,1)$ and by Proposition~\ref{lower-two} if $(p,m)=(2,1)$. As
$M'/M$ and $A/K_0$ are arbitrary, the lower bound holds over $F$ and hence
over $F_0$ by \cite[Proposition~2.5(1)]{MerkurjevSurvey}.
\end{proof}

\begin{proof}[Proof of Corollary~\ref{values}]
By Theorem~\ref{main}, it suffices to show $\ed(\PGL(4))\le5$ and
$\ed(\Alg(8,2))\le8$, which follow from
\cite[Section~1.3 and Corollary~3.10(a)]{LRRS} and
Proposition~\ref{upper-two}, respectively.
\end{proof}

\begin{remark}\label{four-two}
If the characteristic of $F$ is $2$, then
$\ed(\Alg(4,2))=\ed_2(\Alg(4,2))=3$ (see \cite[Theorem~1.1]{BaekCR} if
$\mathbb F_4\subset F$). The lower bound follows from
\cite[Corollary~2.2]{BaekCR}. For a field extension $K/F$, by
\cite[Theorem~16.1]{KMRT} and \cite[Corollary~2.3]{CQM}, the class of
every $A\in\Alg(4,2)(K)$ has the form
$\psi_{a_0}\cup(a_1)+\psi_{a_1}\cup(a_2)$ for some
$a_0,a_1,a_2\in K^\times$, so $A$ descends to $F(a_0,a_1,a_2)$.
\end{remark}

\section{Algebras of degree \texorpdfstring{$12$}{12}}\label{twelve-section}

Let $K/F$ be a field extension and let $A$ be a central simple
$K$-algebra of degree $12$. Then $A\simeq B\otimes_KC$ for central
simple $K$-algebras $B$ and $C$ of degrees $4$ and $3$, respectively,
determined up to isomorphism by $[B]=9[A]$ and $[C]=4[A]$. If
$6[A]=0$, then $2[B]=0$. By Wedderburn's theorem
\cite[Theorem~19.2]{KMRT}, we have $[C]=\chi\cup(c)$ for some
$\chi\in\Ch(K)$ with $3\chi=0$ and $c\in K^\times$. In characteristic
different from $2$, we write $(a,b)$ for the class in $\Br_2(K)$ of the
quaternion algebra $(a,b)_K$ with $a,b\in K^\times$.

\subsection{Characters of order dividing \texorpdfstring{$3$}{3}}\label{cubic-section}
Let $\Z/3$ act on $\PP^1$ over any field by $x\mapsto1/(1-x)$. The quotient map $\PP^1\to\PP^1$
is given by $y=(x^3-3x+1)/(x^2-x)$. The fiber at $y=d$ is defined by $X^3-dX^2+(d-3)X+1$ with
discriminant $\pi(d)^2$ for $\pi=y^2-3y+9$ (see \cite[Section~1.1]{SerreTopics}). Hence, the fiber is a $\Z/3$-torsor if $\pi(d)\ne0$. Let $\theta\in\Ch(F(y))$ be the
character of the generic fiber over $F$.

Let $K$ be any field and let $\chi\in\Ch(K)$ with $3\chi=0$. Descents of $\chi$
to subfields of $K$ are taken among characters of order dividing~$3$. Let
$\sigma\in\Gal(K_\sep/K)$ act on $\PP^1(K_\sep)$ by
$x\mapsto\chi(\sigma)\cdot\sigma(x)$. As the action of $\Z/3$ lifts to
$\GL(2)$ through the matrix
$\left(\begin{smallmatrix}0&-1\\1&-1\end{smallmatrix}\right)$ of order $3$,
the twist of $\PP^1_K$ by $\chi$ is isomorphic to $\PP^1_K$ by Hilbert's
Theorem~90. Since the quotient map is $\Z/3$-invariant, it descends to a
morphism from the twist to $\PP^1_K$. Identifying the twist with $\PP^1_K$,
we obtain the twisted quotient map $\varphi\colon\PP^1_K\to\PP^1_K$.

\begin{lemma}\label{cubic}
Let $s$ be a closed point of $\PP^1_K$ such that $\varphi(s)$ has finite coordinate
$d\in K(s)$ with $\pi(d)\ne0$. Then the restriction of $\chi$ to $K(s)$ is defined over the subfield
generated by $d$. If $K$ is infinite, then $\chi$ is defined over the subfield
generated by some $d\in K$.
\end{lemma}

\begin{proof}
Since $\pi(d)\ne0$, the fiber at $y=d$ of the quotient map is a
$\Z/3$-torsor over the subfield generated by $d$. The
character $\theta_d$ of the torsor satisfies $\sigma(x)=\theta_d(\sigma)\cdot x$
for every geometric point $x$ of the fiber. The point $s$ corresponds to such
an $x$ with $\chi(\sigma)\cdot\sigma(x)=x$ for $\sigma\in\Gal(K(s)_\sep/K(s))$.
We have $\chi=-\theta_d$ in $\Ch(K(s))$ since $\Z/3$ acts freely on the
fiber. If $K$ is infinite, we may take $s\in\PP^1(K)$ outside the finitely many
points over infinity and over the zeros of $\pi$. Then $d\in K$.
\end{proof}

Each fixed point $x_0$ of $\Z/3$ satisfies $x_0^2-x_0+1=0$ and
hence $\pi(3x_0)=0$. As $y-3x_0=(x-x_0)^3/(x^2-x)$, the quotient map is
totally ramified at $x_0$ over the zero $3x_0$ of $\pi$. If
$\mu_3(F_\sep)\not\subset F$ and $K/F$ is an extension with $F$
algebraically closed in $K$, then a primitive cube root of unity $\zeta\in K_\sep$ is
not in $K$ and the zeros $-3\zeta$ and $-3\zeta^2$ of $\pi$ are conjugate
over $K$. Hence, $\theta$ is ramified at the $\pi$-adic valuation of $K(y)$ with
residue field $K(\zeta)$.

\begin{lemma}\label{henselian}
Let $F'$ be a field such that $\mu_3(F'_\sep)\not\subset F'$, let $l\ge1$ be an
integer, let
$M=F'((t_1))\cdots((t_l))$ with the $(t_1,\ldots,t_l)$-adic valuation
$v$, and let $K\subset M$ be a subfield on which $v$ is
Henselian.
\begin{enumerate}
\item Every $\chi\in\Ch(K)$ with $3\chi=0$ is unramified.
\item Let $\chi\in\Ch(K)$ and $\eta\in\Ch(F')$ with $3\chi=3\eta=0$,
and let $b\in K^\times$.
If $\chi\cup(b)=\eta\cup(t_1)$ in $\Br(M)$, then $\eta$ descends to $\oK$.
\end{enumerate}
\end{lemma}

\begin{proof}
(1) As $\oK\subset F'$ and $\mu_3(F'_\sep)\not\subset F'$, the characteristic
of $\oK$ is not $3$. A ramified cyclic cubic extension of $K$ would thus be tame
and totally ramified since $v$ is Henselian on $K$. Then $\oK$ and hence
$F'$ would contain a primitive cube root of unity by
\cite[Proposition~4.1(a)]{Wadsworth}.

(2) By (1), $\chi$ is unramified with residue character $\bar\chi\in\Ch(\oK)$.
Let $M_1=F'(\bar\chi)((t_1))\cdots((t_l))$. As $\bar\chi$ is trivial over
$F'(\bar\chi)$, the character $\chi$ is trivial over $M_1$ and
$\eta\cup(t_1)=0$ in $\Br(M_1)$. If $\eta$ is nontrivial over
$F'(\bar\chi)$, then the index of $\eta\cup(t_1)$ over $M_1$ is $3$ by
Lemma~\ref{formula} for the prime $3$ since $v(t_1)\notin3v(M_1^\times)$.
Hence, $\eta$ is trivial over $F'(\bar\chi)$. Thus, $\eta$ is the restriction
to $F'$ of a multiple of $\bar\chi$ and descends to $\oK$.
\end{proof}

\begin{lemma}\label{density}
Let $K$ be an infinite field of characteristic $3$, let $f$ be a
nonsingular quadratic form in two variables over $K$, and let $z\in K$.
Then the set of $x\in\mathbb A^2(K)$ with $f(x)-z\in\wp(K)$ is dense
in the affine plane.
\end{lemma}

\begin{proof}
Let $Y$ be the surface $f(x)=z+\wp(w)$. As the projection to the $x$-plane is
finite and surjective, it suffices to show that $Y(K)$ is dense in $Y$. If
$f=l_1l_2$ for linear forms $l_1$ and $l_2$, then $(l_1,w)$ are birational
coordinates on $Y$ and $Y(K)$ is dense. Otherwise, $Y$ is rational over a quadratic extension $K'/K$
splitting $f$. Let $P_1,P_2\in Y$ be general points with $w$-coordinates
$w_1\ne w_2$. The polynomial $f(x)-z-\wp(w)$ at $P_1+\lambda(P_2-P_1)$ is
cubic in $\lambda$ with leading coefficient $-(w_2-w_1)^3$. Hence, the line
through $P_1$ and $P_2$ meets $Y$ in a third point $\Phi(P_1,P_2)$. Over $K'$,
the Weil restriction $R_{K'/K}(Y_{K'})$ becomes $Y_{K'}\times Y_{K'}$ with the
two factors exchanged by $\Gal(K'/K)$. As the rational map
$\Phi\colon Y\times Y\dashrightarrow Y$ is symmetric, it descends to a rational
map $R_{K'/K}(Y_{K'})\dashrightarrow Y$ over $K$. The map is dominant as
$\Phi(P_1,\Phi(P_1,P_2))=P_2$. Since $R_{K'/K}(Y_{K'})$ is
$K$-rational, $Y(K)$ is dense.
\end{proof}

\subsection{Upper bounds}

\begin{lemma}\label{common-slot}
Let $K$ be an imperfect field of characteristic $2$ containing
$F$, let $B$ be a quaternion $K$-algebra, and let $\chi\in\Ch(K)$ with
$3\chi=0$. Then $[B]=\psi_a\cup(d)$ for some $a\in K$ and
$d\in K\setminus K^2$ such that $\chi$ is defined over $F(d)$.
\end{lemma}

\begin{proof}
Write $[B]=\psi_{a'}\cup(b)$ with $b\notin K^2$, taking $a'=0$
if $B$ is split. As $K/K^2$ is purely inseparable, $\chi$ is defined over
$K^2$. Let $\varphi$ be the twisted quotient map for $\chi$ over $K^2$ and
choose $t\in K^2$ such that $\varphi(s)$ has finite coordinate $d$ with $\pi(d)\ne0$ for
the closed point $s$ with coordinate $b+t$. By Lemma~\ref{cubic}, $\chi$ is
defined over $\mathbb F_2(d)$ and hence over $F(d)$. The extension
$K^2(b)/K^2(d)$ is purely inseparable and separable since the fiber of
$\varphi$ at $y=d$ is \'etale. Hence, $K^2(d)=K^2(b)$ and $d=x_1^2+bx_2^2$
for some $x_1,x_2\in K$ with $x_2\ne0$. Thus,
$[B]=\psi_{a'}\cup(bx_2^2)=\psi_a\cup(d)$ for $a=a'd/(bx_2^2)$ by
\cite[(2)]{CQM}.
\end{proof}

\begin{proposition}\label{pgl-six}
If the characteristic of $F$ is $2$ or $3$, then $\ed(\PGL(6))=2$.
\end{proposition}

\begin{proof}
The lower bound holds by \cite[Section~6]{ABGV}. Let $A\simeq B\otimes_KC$
be a central simple algebra of degree $6$ over a field extension $K/F$,
with $B$ a quaternion algebra and $[C]=\chi\cup(c)$. We may assume that $K$ is
infinite and, as $\ed(\PGL(3))=2$, that $B$ is not split. We show that
$A$ is defined over $F(u,d)$ for some $u,d\in K^\times$.

In characteristic $3$, write $\chi=\psi_z$ and $[B]=(a,b)$. Let $d=b^3c^{-2}$, so that $d/b$ is a square and $d/c$ a cube. By
Lemma~\ref{density}, the nonsingular binary form $a(X^2-dY^2)$ has a
nonzero value $u$ with $u-z\in\wp(K)$. As $u/a$ is a norm from $K(\sqrt d)$, we have $[B]=(a,d)=(u,d)$ and
$[C]=\psi_z\cup(d)=\psi_u\cup(d)$.

In characteristic $2$, $K$ is imperfect as $B$ is not split.
Write $[B]=\psi_a\cup(d)$ with $\chi$ defined over $F(d)$ as in
Lemma~\ref{common-slot}. For $s,t\in K$, we have
$\psi_{s^2+dt^2}\cup(d)=\psi_s\cup(d)$, since $\psi_{s^2}=\psi_s$ and the class
of $X/t$ in $K[X]/(X^2+X+dt^2)$ has norm $d$ if $t\ne0$. Let $x=a^2+dc^2$,
which is nonzero as $d\notin K^2$, and let $u=x^3c^{-2}$. Then
$u/c=(x/c)^3$ and $u/d=x^2+d(ax/(dc))^2$, so that
$[B]=\psi_x\cup(d)=\psi_{u/d}\cup(d)$ and $[C]=\chi\cup(u)$.
\end{proof}

In the proof of Proposition~\ref{upper-twelve}, let $\Gamma=(\Z/2)^2$ and
$G=\Gamma(1)\subset\PGL(4)$. For a generating tuple $s=(s_1,s_2)$ of $\Gamma$,
let $V=V(s,1)$ be as in Proposition~\ref{quiver}.
Write
\[
 f_i=\prod_{\gamma\in\Gamma}x_{\gamma,i},\qquad
 g_\omega=\prod_{\gamma\in\omega}x_{\gamma,1},\qquad
 g=\sum_\omega g_\omega
\]
for the two cosets
$\omega$ of $\langle s_1\rangle$. Each product is $G^\circ$-invariant, as
translation by the corresponding $s_i$ preserves the index set. As
$\Gamma$ permutes the cosets, $f_1,f_2$ and $g$ are
$G$-invariant.

\begin{proposition}\label{upper-twelve}
We have $\ed(\PGL(12))\le6$, and $\ed(\PGL(12))\le5$ if
$\mu_3(F_\sep)\subset F$.
\end{proposition}

\begin{proof}
Write $A\simeq B\otimes_K C$ as above. We may assume that $K$ is
infinite. By a theorem of Albert, if $B$ is a division algebra, then $B$
has a $\Gamma$-Galois maximal subfield (see \cite[Section~1.3]{LRRS}).
Otherwise, $B\simeq M_2(B_1)$ contains $S\times S$ for a quadratic
\'etale subalgebra $S$ of a quaternion algebra $B_1$. Hence, $B$ comes from
some $\xi\in H^1(K,G)$.

By Proposition~\ref{quiver} and \cite[Part~I, Example~5.4]{GMS},
there is a $G$-invariant open subset $U\subset V$ on which all coordinates
are nonzero and such that $U\to U/G$ is a $G$-torsor. The twist $U_\xi$
is open in the $K$-vector space $V_\xi$. For $x\in U_\xi(K)$, let $K_x$ be the
residue field of the image of $x$ in $U/G$. The fiber of $U\to U/G$
over the image of $x$ is a descent of $\xi$ to $K_x$.
Hence, $B$ descends to $K_x$, and the value at $x$ of every $G$-invariant regular
function on $U$ lies in $K_x$. We have $\trdeg_F(K_x)\le\dim(U/G)=5$.

Let $\Gm^2$ act on $V$ by $(tx)_{\gamma,i}=t_ix_{\gamma,i}$. The action
commutes with $G$ and multiplies $f_i$ by $t_i^4$. Since $4\equiv1$ modulo $3$
and every coset of $K^{\times3}$ is dense in $\Gm$, we may replace $x\in U_\xi(K)$ by
some $tx\in U_\xi(K)$ with $t\in\Gm^2(K)$ and assume that
$f_2(x)\in cK^{\times3}$. Then $A$ descends to $K_x(d)$ for some
$d\in K$ by Lemma~\ref{cubic}. If $F$ contains a
primitive cube root of unity $\zeta$, write $\chi$ as the Kummer character of some
$z\in K^\times$ with respect to $\zeta$ and choose $t$ so that
also $f_1(x)\in zK^{\times3}$. Then $A$ descends to $K_x$.

In characteristic $3$, write $\chi=\psi_z$ and let $K'$ be the quadratic
\'etale $K$-algebra given by the image of $\xi$ in
$H^1(K,\Gamma/\langle s_1\rangle)$. Let
$\varepsilon\in\Gm^{\Gamma/\langle s_1\rangle}$ act on $V$ by multiplying
$x_{\gamma,1}$ by $\varepsilon_\omega$ for $\gamma\in\omega$. As $G$
permutes the two factors, the twist $R_{K'/K}(\Gm)$ acts on $V_\xi$. The
twist of $(g_\omega)_\omega$ sends $x$ to a unit $a\in K'$. For
$\varepsilon\in K'^\times$, we have $f_2(\varepsilon x)=f_2(x)$ and
$g(\varepsilon x)=\Tr_{K'/K}(a\varepsilon^2)$, a nonsingular binary form in
$\varepsilon$. Since $U_\xi$ is open, by Lemma~\ref{density}, we may
replace $x$ by some $\varepsilon x\in U_\xi(K)$ and assume that
$g(x)-z\in\wp(K)$. Then $[C]=\psi_{g(x)}\cup(f_2(x))$ and $A$ descends to
$K_x$.
\end{proof}

\begin{proposition}\label{upper-twelve-six}
We have $\ed(\Alg(12,6))\le5$, and $\ed(\Alg(12,6))\le4$ if
$\mu_3(F_\sep)\subset F$. If the characteristic of $F$ is $2$, then
$\ed(\Alg(12,6))\le3$.
\end{proposition}

\begin{proof}
Let $A\in\Alg(12,6)(K)$ and write $A\simeq B\otimes_K C$ as above. By \cite[Theorem~16.1]{KMRT}, $B\simeq B_1\otimes_KB_2$ for quaternion
algebras $B_1$ and $B_2$, since $2[B]=0$. As $B_2\otimes_KC$ has degree
$6$, we have $\ed(\Alg(12,6))\le2+\ed(\PGL(6))$. By
Proposition~\ref{pgl-six} and \cite[Section~6]{ABGV}, $\ed(\PGL(6))$ is at
most $3$ and equal to $2$ if $\mu_3(F_\sep)\subset F$.

In characteristic $2$, we may assume that $K$ is imperfect, since
over a perfect $K$ the algebra $B$ is split and $\ed(\PGL(3))=2$.
Write $[B_1]=\psi_a\cup(d)$ with $\chi$ defined over $F(d)$ as in
Lemma~\ref{common-slot}, and $[B_2]=\psi_{a_2}\cup(b_2)$. Set
$b=b_2^3c^4$, so that $b/b_2$ is a square and $b/c$ a cube. For $w=(a_2+d^2a)/(d^2+d)$ and
$u=a+\wp(w)$, we have $a_2-d^2u=\wp(dw)$. Hence,
$[A]=\psi_u\cup(d)+\psi_{d^2u}\cup(b)+\chi\cup(b)$ is defined over
$F(u,d,b)$.
\end{proof}

\subsection{Lower bounds}

\begin{proposition}\label{lower-six}
Suppose that the characteristic of $F$ is not $2$ and that
${\mu_3(F_\sep)\not\subset F}$. Then $\ed(\Alg(12,6))\ge5$.
\end{proposition}

\begin{proof}
Let $M=F(y)((t_1))\cdots((t_4))$, and let $A$ be the central simple
$M$-algebra of degree $12$ with class $(t_1,t_2)+(t_3,t_4)+\theta\cup(t_1)$.
Let $A_0$ be a descent of $A$ in $\Alg(12,6)$ to a field $K_0$, let $K$
be the algebraic closure of $K_0$ in $M$, so that $v$ is Henselian on $K$,
and write $(A_0)_K\simeq B'\otimes_KC'$ as above. As $[C'_M]=4[A]=\theta\cup(t_1)$,
$\theta$ descends to $\oK$ by Lemma~\ref{henselian}(2). Since $\theta$ is ramified at the $\pi$-adic
valuation of $F(y)$, we have $\oK\ne F$. Hence, $\trdeg_F(\oK)\ge1$, as $F$
is algebraically closed in $F(y)$.

Let $\Lambda=v(M^\times)/2v(M^\times)$ with basis the classes $e_i$ of
$v(t_i)$, and let $\Lambda_K$ be the image of $v(K^\times)$. As
$v(a)\wedge v(1-a)=0$ for $a\ne0,1$, there is a homomorphism from
$\Br_2(M)$ to $\bigwedge^2\Lambda$ sending $(a,b)$ to $v(a)\wedge v(b)$ by
Merkurjev's theorem (see \cite[Theorem~8.6.5]{GS}). As $6[A_0]=0$, the
class $[B']$ is the sum of two quaternion classes over $K$
\cite[Theorem~16.1]{KMRT}, and hence the image $e_1\wedge e_2+e_3\wedge e_4$
of $[B'_M]$ lies in $\bigwedge^2\Lambda_K$. As contraction with a nonzero
linear form on $\Lambda$ vanishing on $\Lambda_K$ maps $\bigwedge^2\Lambda_K$
to $0$ but not $e_1\wedge e_2+e_3\wedge e_4$, we have $\Lambda_K=\Lambda$.
Thus, $v(K^\times)$ has rank $4$, and
$\trdeg_F(K_0)=\trdeg_F(K)\ge4+1$ by Lemma~\ref{valued}(1).
\end{proof}

In Lemma~\ref{cubic-torus} and the proof of Proposition~\ref{lower-twelve},
let $\Gamma=(\Z/2)^2$ and let $L/F$ be a Galois field extension with
group $\Gamma$ such that $\mu_3(L_\sep)\not\subset L$. In
Section~\ref{torus-section} take $(p,n,m,r,q)=(2,2,2,2,1)$ and $N=S=L$,
so that $h=4$. As $[L:F]=4$, we have $\Br(L_K/K)=\Br_4(L_K/K)$ for every
field extension $K/F$. For $F'=F(y)$ and for $F'=F(\zeta)$ with a
primitive cube root of unity $\zeta$, the field $L_{F'}$ has Galois group
$\Gamma$, and $E_0F'$ is the function field of $T'/T$ over $F'$. As $F'$ is
algebraically closed in $E_0F'$, the algebra $L_{E_0F'}$ is a field.
Let $\alpha_0\in\Br(L_{E_0}/E_0)$ be the class of the
generic $T$-torsor, let $\alpha_y$ be the image of $\alpha_0$ over $E_y=E_0(y)$,
let $M_y=E_y((t_1))((t_2))$, and let
\[
 \beta_y=(\alpha_y)_{M_y}+\chi_1\cup(t_1)+\chi_2\cup(t_2).
\]
In Lemma~\ref{cubic-torus}, the $\pi$-adic valuation raises the lower bound of
Corollary~\ref{generic} by one.

\begin{lemma}\label{cubic-torus}
Let $K_0$ be a field with $F\subset K_0\subset M_y$ such that $\beta_y$ is the
image of a class in $\Br(L_{K_0}/K_0)$ and $\theta$ descends to the
residue field of $K_0$ for $v$. Then $\trdeg_F(K_0)\ge6$.
\end{lemma}

\begin{proof}
Let $w$ be the composite of $v$ with the $\pi$-adic valuation of $E_y$,
with $\pi$ as in Section~\ref{cubic-section}. Then $w$ has
residue field $E_0(\zeta)$, and $w(t_1),w(t_2),w(\pi)$ form a basis of
$w(M_y^\times)$. By Lemma~\ref{specialization} for $(M_y,w)$ and the field
$E_0$, on which $w$ is trivial, with $K=K_0$, the elements $t_1,t_2,\pi$
and the characters $\chi_1,\chi_2,0$, the class $(\alpha_0)_{E_0(\zeta)}$
is the image of a class in $\Br(L_{K_1}/K_1)$ for a field $K_1\subset E_0(\zeta)$, and
$w(t_i)\in w(K_0^\times)+2w(M_y^\times)$ for $i=1,2$. Hence,
$v(K_0^\times)\simeq w(K_0^\times)/(w(K_0^\times)\cap\Z\,w(\pi))$ has rank
$2$. Since $\theta$ is ramified at the $\pi$-adic valuation of $E_y$ and
descends to the residue field of $K_0$ for $v$, the $\pi$-adic valuation
is nontrivial on the residue field, that is,
$w(K_0^\times)\cap\Z\,w(\pi)\ne0$. Thus, $w(K_0^\times)$ has rank $3>r$. By
Lemma~\ref{specialization}(1) and Corollary~\ref{generic} over $F(\zeta)$,
we obtain $\trdeg_F(K_0)\ge\trdeg_F(K_1(\zeta))+1\ge6$.
\end{proof}

\begin{proposition}\label{lower-twelve}
Suppose that $\mu_3(F_\sep)\not\subset F$. Then $\ed(\PGL(12))\ge6$.
\end{proposition}

\begin{proof}
Denote the given base field by $F_0$. Take $L$ to be the function
field of the regular representation of $\Gamma$ over $F_0$
and $F=L^\Gamma$. Then $\mu_3(L_\sep)\not\subset L$, and it suffices to
prove the lower bound over $F$. As $L_{E_y}$ is a field splitting
$\alpha_y$, we have $\ind(\beta_y)=4$ by Lemma~\ref{formula}. Write $D_y$
for the division algebra of class $\beta_y$ and let
$A_y=D_y\otimes_{M_y}C_y$, where $[C_y]=\theta\cup(t_1)$ and
$\deg C_y=3$.

Let $A_0$ be a descent of $A_y$ to a field $K_0$, let $K$ be the algebraic
closure of $K_0$ in $M_y$, so that $v$ is Henselian on $K$, and write
$(A_0)_K\simeq B'\otimes_KC'$ as above. Then $B'$ is a
division algebra with $B'_{M_y}\simeq D_y$. As
$[C'_{M_y}]=4[A_y]=\theta\cup(t_1)$, $\theta$ descends to $\oK$ by
Lemma~\ref{henselian}(2). By a theorem of Albert, $B'$ has a
$\Gamma$-Galois maximal subfield $L'$ (see \cite[Section~1.3]{LRRS}).
For each quadratic subfield $R$ of $L'_{M_y}\subset D_y$,
we have $\ind((\beta_y)_R)=2$ by Lemma~\ref{embed}. We follow the proof of
Lemma~\ref{degree-p} for $R$ over $M_y$ with $J=F$ and $q=1$.
Case~(2) does not hold since $q=1$. In case~(3),
$\alpha_y-\psi\cup(\omega)$ is split by $(L_0)_{E_y}$, and $L_0=F(\psi')$ for
some $\psi'\in\Gamma^*$. Hence, $\alpha_y=\psi\cup(\omega)+\psi'\cup(u)$
for some $u\in E_y^\times$. Thus, $\alpha_y$ is the image of a class in
$\Br(L_{K_1}/K_1)$ for $K_1=F(y,\omega,u)$, which contradicts
Corollary~\ref{generic} over $F(y)$, as $\trdeg_{F(y)}(K_1)\le2$. Therefore,
each $R$ is isomorphic to a subfield of $L_{M_y}$, and
$L'_{M_y}$, generated by such $R$, is isomorphic to $L_{M_y}$ by
Section~\ref{torus-section}. By Lemma~\ref{closed}, we have
$L'\simeq L_K$. Hence, $[B']\in\Br(L_K/K)$ maps to $\beta_y$, and
$\trdeg_F(K_0)=\trdeg_F(K)\ge6$ by Lemma~\ref{cubic-torus} for $K$.
\end{proof}

\begin{proof}[Proof of Corollary~\ref{twelve}]
The map $A\mapsto B$ commutes with field extensions and has the section
$B\mapsto M_3(B)$. Hence, $\ed(\PGL(12))\ge\ed(\PGL(4))=5$ by
Corollary~\ref{values} and \cite[Corollary~1.2]{MerkurjevSquare}, and
$\ed(\Alg(12,6))\ge\ed(\Alg(4,2))$, which is equal to $4$ if the
characteristic of $F$ is different from $2$ \cite[Remark~8.2]{BM} and
to $3$ if the characteristic of $F$ is $2$ (Remark~\ref{four-two}). The
statement follows from Propositions~\ref{upper-twelve}, \ref{upper-twelve-six},
\ref{lower-six} and~\ref{lower-twelve}.
\end{proof}

\section{Noncrossed products}

To prove Corollary~\ref{noncrossed} for $p=2$, we specialize Galois subfields of
the generic algebra of Lemma~\ref{nc-comparison} to the algebras of
Section~\ref{exp-two} ($n\ge5$) and Lemma~\ref{nc-sixteen} ($n=4$).

\begin{lemma}\label{nc-comparison}
Let $F$ be a field of characteristic $2$, let $G=\GL(2^n)/\mu_2$ with
$n\ge3$, and let $D$ be the algebra of the generic $G$-torsor over
$K=F(\GL(V)/G)$ for a faithful representation $V$. Then $D$ is a division algebra of exponent $2$. Let $\Delta$ be a finite group
such that $D_{K'}$ contains a $\Delta$-Galois subfield for an
extension $K'/K$ of odd degree.
\begin{enumerate}
\item Every division algebra of degree $2^n$ and exponent $2$ over
an extension $K_1/F$ contains a $\Delta$-Galois subfield after
an extension of $K_1$ of odd degree.
\item The group $\Delta$ is elementary abelian.
\end{enumerate}
\end{lemma}

\begin{proof}
By \cite[Theorems~2.9 and~4.1]{MerkurjevCM},
$\ed_2^{\Alg(2^n,2)}(D)=\ed_2(\Alg(2^n,2))$. As in the proof of
\cite[Corollary~1.2]{Baek}, if $D$ is not a division algebra, then
$D\simeq M_2(B)$ for some $B\in\Alg(2^{n-1},2)(K)$ and
$\ed_2^{\Alg(2^n,2)}(D)\le\ed_2(\Alg(2^{n-1},2))<\ed_2(\Alg(2^n,2))$ by
Theorem~\ref{main}, a contradiction.

(1) We
apply Lemma~\ref{specialize-subfield} to the versal $G$-torsor
$\GL(V)\to\GL(V)/G$ with $p=2$.

(2) Take $\Gamma=(\Z/2)^n$ acting trivially on $F$. Let $B/F_1$ be the
crossed product of \cite[(3.2.8)]{McKinnie} with $\Gamma$-Galois maximal
subfield $S$, and let $M=F_1((t_1))\cdots((t_n))$. For a suitable basis $\chi_1,\ldots,\chi_n$
of $\Gamma^*$, the associated power series generic abelian crossed
product $A$ has class $[B_M]+\sum_i\chi_i\cup(t_i)$
(see \cite[Remarks~5.16(b)]{JW}). As $F$ has
characteristic $2$ and $n\ge3$, we have $2[B]=0$, and every Galois
subfield of $A_{M'}$ for an extension $M'/M$ of odd degree has Galois
group isomorphic to a quotient of $\Gamma$ by \cite[Remark~3.2.7 and
Corollaries~3.2.11 and~2.1.2]{McKinnie}. Then $2[A]=0$, and
$A$ is a division algebra of degree $2^n$ by Lemma~\ref{formula}, since
$S$ splits $B$. By (1) applied to $A$, the group $\Delta$ is
isomorphic to a quotient of $\Gamma$, hence is elementary abelian.
\end{proof}

\begin{lemma}\label{nc-quaternion}
Let $F$ be a field of characteristic $2$. There are a field
extension $K/F$, a Galois field extension $L/K$ with group $(\Z/2)^3$, a
class $\alpha\in\Br_2(K)$ and a quaternion $L$-algebra $C$ with
$[C]=\alpha_L$ such that $L\otimes_KR$ does not split $C$ for any
finite field extension $R/K$ of degree not divisible by $4$.
\end{lemma}

\begin{proof}
We follow the proof of \cite[Proposition~5.4]{Baek}, replacing the Kummer
triquadratic extension by an Artin--Schreier triquadratic extension.
Let $L_0=F(x_1,x_2,x_3)$ be a rational function field and let
$F_1=F(\wp(x_1),\wp(x_2),\wp(x_3))$. The three automorphisms
$x_i\mapsto x_i+1$, each fixing the other variables, generate
$\Gamma=\Gal(L_0/F_1)\simeq(\Z/2)^3$.
Let $G=R_{L_0/F_1}(\GL(2))/\mu_2$, with $\mu_2$ embedded diagonally,
and let $\xi$ be the generic $G$-torsor over $K=F_1(\GL(V)/G)$ for a
faithful representation $V$.
As $\GL(V)$ is a rational variety, $F_1$ is algebraically closed in
$K\subset F_1(\GL(V))$. Hence,
$L=L_0\otimes_{F_1}K$ is a field.
Let $\alpha\in H^2(K,\mu_2)=\Br_2(K)$ be the image of $\xi$
under the connecting map of $1\to\mu_2\to R_{L_0/F_1}(\GL(2))\to G\to1$,
and let $C$ be the quaternion $L$-algebra associated with $\xi$.
Then $[C]=\alpha_L$ by naturality of connecting maps.
As in the proof of \cite[Proposition~5.4]{Baek}, every zero-cycle on
$Y=R_{L/K}(\SB(C))$ has degree divisible by $4$, since the results of
\cite{KMCD} used there hold over any base field.

If $L\otimes_KR$ splits $C$ for a finite field extension $R/K$, then $Y$
has a point over $R$ and hence a zero-cycle of degree $[R:K]$, so
$4\mid[R:K]$.
\end{proof}

\begin{lemma}\label{nc-sixteen}
Let $F$ be a field of characteristic $2$. There is a central division
algebra $A$ of degree $16$ and exponent $2$ over a field extension $M/F$
such that, for every field extension $M'/M$ of odd degree, the
algebra $A_{M'}$ contains no $(\Z/2)^4$-Galois maximal subfield.
\end{lemma}

\begin{proof}
We modify the proof of \cite[Lemma~5.5]{Baek}. Let $K$, $L$, $\alpha$
and $C$ be as in Lemma~\ref{nc-quaternion}, and let $\Gamma=\Gal(L/K)$.
Let $M=K((t_1))((t_2))((t_3))$. For a basis $\chi_1,\chi_2,\chi_3$ of $\Gamma^*$, let
$A/M$ be the division algebra of class $\alpha_M+\sum_i\chi_i\cup(t_i)$.
For every extension $M'/M$ of odd degree with residue field $K'$, let
$L'=L_{K'}$. By \eqref{defect}, the residue
degree $[K':K]$ and the ramification index are odd. Thus, $L'$ is a
field and the $v(t_i)$ are independent modulo $2v(M'^\times)$. By
Lemmas~\ref{formula} and~\ref{nc-quaternion}, the algebra $A_{M'}$ has
index $8\ind(C_{L'})=16$ and residue division algebra $C_{L'}$. Hence, $A$
has degree $16$ and exponent $2$, and $A_{M'}$ is a division algebra.

Suppose that $A_{M'}$ contains a $(\Z/2)^4$-Galois maximal subfield $S$.
By \cite[Theorem~5.15(b)]{JW} (see the proof of Lemma~\ref{formula}),
$\bar S L'$ is a maximal subfield of $C_{L'}$.

Let $J=\bar S\cap L'$. As $L'/K'$ is abelian, so is $J/K'$, and
$[\bar S:J]=[\bar S L':L']=2$. The unramified lift of $J$ in $S$ defines a
surjection $\Gal(S/M')\to\Gal(J/K')$ by restriction. As $\Gal(S/M')$ is elementary
abelian, it has a subgroup $H$ mapping isomorphically onto
$\Gal(J/K')$. Thus, $H$ acts faithfully on $\bar S$ through residues, and
$R=\bar S^H$ satisfies $[\bar S:R]=[J:K']$ and $R\cap L'=R\cap J=J^H=K'$. Hence,
$[R:K']=[\bar S:J]=2$, and $L\otimes_KR\simeq L'R=\bar S L'$ by degree.
Thus, $L\otimes_KR$ splits $C$, which contradicts Lemma~\ref{nc-quaternion} as
$[R:K]=2[K':K]$.
\end{proof}

\begin{proof}[Proof of Corollary~\ref{noncrossed}]
For odd $p$, we follow the proof of \cite[Corollary~1.2]{Baek},
replacing \cite[Theorem~1.1]{Baek} by Theorem~\ref{main}. We compare
$\ed_p^{\Alg(p^n,p^n)}(D)=p^{2n-2}+1$ for the algebra $D$ of a generic
$\GL(p^n)/\mu_p$-torsor with the upper bound of \cite[Theorem~1.2]{MR} for
algebras with a Galois subfield. As $\ind(p[A])\mid p^{n-1}$
for every central simple algebra $A$ of degree $p^n$ by
\cite[Corollary~10.5]{KMRT}, the inequality of \cite[Lemma~5.1]{Baek}
holds in characteristic $p$. Moreover, \cite[Theorems~2.9 and~4.1]{MerkurjevCM}
and \cite[Theorem~1.2]{MR} hold over any base field.

Let $p=2$, and let $D/K$ be the generic division algebra of
Lemma~\ref{nc-comparison} over the given base field $F_0$. Let $K'/K$ be an extension of odd
degree, so that $D_{K'}$ is a division algebra, and let $S$ be a Galois
subfield of $D_{K'}$. Then $\Gal(S/K')\simeq(\Z/2)^k$ for some $k$
by Lemma~\ref{nc-comparison}(2). If $n=4$ and $k=4$, then by
Lemma~\ref{nc-comparison}(1), the algebra of Lemma~\ref{nc-sixteen}
contains a $(\Z/2)^4$-Galois maximal subfield after an extension of odd
degree, a contradiction.

Let $n\ge5$, and let $A/M$ be the algebra $D/M$ of
Section~\ref{exp-two} over $F=N^W$ as in Section~\ref{torus-section},
so that $r=4$. By Corollary~\ref{index}, $A$ is a division algebra. By
Lemma~\ref{nc-comparison}(1), $A_{M'}$ contains a $(\Z/2)^k$-Galois
subfield $S'$ for some extension $M'/M$ of odd degree.
By Proposition~\ref{rigid-two} with $J=F$, every quadratic
subfield of $S'$ is isomorphic to a subfield of $L_{M'}$. As $S'$ is
generated by such subfields, $S'$ embeds in $L_{M'}$ by
Section~\ref{torus-section}, so $k\le4<n$ as $[L:F]=16$.
Hence, $D_{K'}$ is a noncrossed product.
\end{proof}

\begin{remark}\label{galois-closure}
(1) In the proof of Corollary~\ref{noncrossed} for $p=2$ and $n\ge5$,
we have shown that $\Gal(S/K')$ embeds in $(\Z/2)^4$.
(2) Let $A$ be a noncrossed product of degree $16$ and exponent $2$ over a
$2$-closed field $K$. By Proposition~\ref{structure}, $A$ contains a maximal subfield $L'R$ with
$L'/K$ biquadratic and $R/K$ separable of degree $4$. The
Galois closure $N$ of $L'R/K$ splits $A$. By the actions on $L'$ and on
the four $K$-embeddings of $R$ in $N$, the $2$-group $\Gal(N/K)$ embeds in
$(\Z/2)^2\times Q$ for a Sylow $2$-subgroup $Q$ of the symmetric group
$S_4$, a dihedral group of order $8$. Every finite Galois splitting field of $A$ has
degree $2^k$ with $k\ge4$, and $k\ne4$ by Lemma~\ref{embed}. Hence, $[N:K]=32$ is the least such degree, and $\Gal(N/K)\simeq(\Z/2)^2\times Q$
(cf.\ \cite[Problem~2.4]{ABGV}). By Corollary~\ref{noncrossed} with
$n=4$ and \cite[Corollary~1.2]{Baek}, such algebras exist in every
characteristic, as a Galois maximal subfield over a $2$-closure descends
to an extension of odd degree.
\end{remark}

\section{Split groups of type \texorpdfstring{$A$}{A}}\label{typeA-section}

Let $F_0$ be a field of characteristic
$p$, let $d$, $e$, $n$ and $m$ be as in Corollary~\ref{typeA},
and let $G=\SL(p^n)/\mu_{p^m}$.
By \cite[Remark~1(i)]{BaekInv} and \cite[Section~6]{ChM}, we have
\begin{equation}\label{typeA-upper}
 \ed(\SL(d)/\mu_e)\le\ed(\Alg(d,e))+1,\quad
 \ed_p(G)\le\ed_p(\Alg(p^n,p^m))+1
\end{equation}
and $\ed_p(\SL(d)/\mu_e)=\ed_p(G)$, which is $0$ if $m=0$ and $\ed_p(\PGL(p^n))$ if $m=n$. The results of \cite{ChM} that we use hold in
characteristic $p$.

In Lemma~\ref{typeA-fiber} and the proof of
Proposition~\ref{typeA-lower}, suppose that $1\le m<n$ and
$(p,n,m)\ne(2,2,1)$, and let $u$ be an indeterminate. For odd $p$, we take $r=2$ and cyclic $Q$;
for $p=2$ and $m=1$, we take $r$ and $Q$ as in Section~\ref{exp-two};
for $p=2$ and $m\ge2$, we choose $r$ and $Q$ as in
Section~\ref{lower-choice}, with the versal torsor $V_0\times\mathbb A^1\to Z\times\mathbb A^1$
in place of $V_0\to Z$ for $r=2$. In each case, we take $F=N^W$ as in
Section~\ref{torus-section}, and $h+p^{n-m}=\ed_p(\Alg(p^n,p^m))$ by
Theorem~\ref{main}.
Let $T^{(1)}=R^{(1)}_{S/F}(\Gm)/\mu_{p^m}\subset G$, where
$R^{(1)}_{S/F}(\Gm)$ is the norm-one torus. The norm induces an exact
sequence
\begin{equation}\label{typeA-seq}
 1\to T^{(1)}\to T\to\Gm\to1.
\end{equation}
The map $t\mapsto t^{p^m}$ identifies the subtorus
$\Gm/\mu_{p^m}$ of $T$ with $\Gm$, on which the norm is
$x\mapsto x^{p^{n-m}}$. Hence, by naturality of connecting maps, for each field extension
$K/F$ the connecting map $\partial\colon K^\times\to H^1(K,T^{(1)})$
is the Kummer map $K^\times\to H^1(K,\mu_{p^{n-m}})$ followed by the map
induced by the inclusion of the center $\mu_{p^{n-m}}$ of $G$ in
$T^{(1)}$ (cf.\ the proof of \cite[Lemma~5.1]{ChM}). Let $J=F(\chi_1)$.
As $m<n$ and $[S:J]=p^{n-1}$, the
norm from $S$ to $J$ is trivial on $\mu_{p^m}$. Hence, the norm maps
\eqref{typeA-seq} to the exact sequence
\[
 1\to R^{(1)}_{J/F}(\Gm)\to R_{J/F}(\Gm)\to\Gm\to1,
\]
with the
identity on $\Gm$. The induced map
\[
 H^1(K,T^{(1)})\to K^\times/\operatorname{N}_{J_K/K}(J_K^\times)
\]
sends $\partial(c)$ to the class of $c$. For $\rho\in H^1(K,T^{(1)})$, the Brauer class of
the image of $\rho$ in $H^1(K,G)$ corresponds under \eqref{classes} to the image of
$\rho$ in $H^1(K,T)$ (cf.\ \cite[Section~4]{ChM}).

Let $\alpha_0\in\Br_{p^m}(S_{E_0}/E_0)$ be the class of the generic
$T$-torsor over $E_0=F(T'/T)$. Let $E_1$ and $E$ be $p$-closures of
$E_0$ and $E_0(u)=F((T'\times\Gm)/T)$, respectively, let
$\alpha=(\alpha_0)_E$, let $M$, $\beta$ and $D$ be as in
Section~\ref{algebra-section} for $T'\times\Gm$, and let
$R=E_0(u,t_1,\ldots,t_r)$. By
Hilbert's Theorem~90, the class
$(\alpha_0)_R+\sum_i\chi_i\cup(t_i)$ in $H^1(R,T)$ lifts to
$H^1(R,T^{(1)})$. As $\partial(c)$ maps to zero in $H^1(R,T)$ for
$c\in R^\times$, there is a lift $\sigma$ mapping to the class of $u$ in
$R^\times/\operatorname{N}_{J_R/R}(J_R^\times)$. Let $\xi\in H^1(R,G)$ be
the image of $\sigma$.

Let $Y_0$ be a $p$-closure of $E_1((u))$ and $Y$ a $p$-closure
of $Y_0((t_1))\cdots((t_r))$. As $Y_0$ and $Y$ are $p$-closed,
we may choose $E\subset Y_0$ and a $p$-closure $\wM$ of $M$ in
$Y$. The composite of the $(t_1,\ldots,t_r)$-adic valuation with the
$u$-adic valuation on $Y_0$ extends to a Henselian valuation $w$ on
$Y$ with residue field $E_1$. Identifying
$w(u),w(t_1),\ldots,w(t_r)$ with the standard basis of $\Z^{r+1}$,
we have $\Z^{r+1}\subset w(Y^\times)\subset\Z_{(p)}^{r+1}$ by \eqref{defect}
for the finite subextensions of $Y_0/E_1((u))$ and of
$Y/Y_0((t_1))\cdots((t_r))$, which have degree prime to $p$. As
$N_{E_1}$ is a field, so is $N_Y$, with
$w(N_Y^\times)=w(Y^\times)$ by Lemma~\ref{valued}(2). By the following lemma,
every lift of $\xi_Y$ to $T^{(1)}$ determines $w(u)$ modulo $p\,w(Y^\times)$.
In the proof of Proposition~\ref{typeA-lower}, $u$ raises the lower bound of
Theorem~\ref{main} by one.

\begin{lemma}\label{typeA-fiber}
Let $\rho\in H^1(Y,T^{(1)})$ map to $\xi_Y$ in
$H^1(Y,G)$. If $z\in Y^\times$ represents the image of $\rho$ in
$Y^\times/\operatorname{N}_{J_Y/Y}(J_Y^\times)$, then
$w(z)-w(u)\in p\,w(Y^\times)$.
\end{lemma}

\begin{proof}
The images of $\rho$ and $\sigma_Y$ in $H^1(Y,T)$ both correspond
under \eqref{classes} to $\beta_Y$, the Brauer class of $\xi_Y$. By
exactness of \eqref{typeA-seq}, $\rho=\sigma_Y+\partial(x)$ for some
$x\in Y^\times$. As $\rho$ and $\sigma_Y$ both map to $\xi_Y$ and $\partial(x)$ comes from the
center of $G$, the element $x$ lies in
$(Y^\times)^{p^{n-m}}\Nrd(D_Y^\times)$ by \cite[Lemma~3.1]{ChM}.
Since $\ind((\alpha_0)_{L_{E_1}})=q$ by Corollary~\ref{index} for $T'$ and the
$w(t_i)$ are independent modulo $p\,w(Y^\times)$, we have
$\ind(\beta_Y)=p^rq=p^n$ and
$p\,w(D_Y^\times)\subset w(Y^\times)$ by
Lemma~\ref{formula}. Hence, $w(\Nrd(D_Y^\times))=p^nw(D_Y^\times)\subset
p^{n-1}w(Y^\times)$, and $w(x)\in p\,w(Y^\times)$ as $m<n$. By the choice of
$\sigma$, the element $z/(ux)$ is a norm from the field $J_Y\subset N_Y$
of degree $p$, so $w(z)-w(u)\in p\,w(N_Y^\times)=p\,w(Y^\times)$.
\end{proof}

\begin{proposition}\label{typeA-lower}
Let $1\le m<n$ and $(p,n,m)\ne(2,2,1)$. Then
\[
 \ed_p(G)\ge\ed_p(\Alg(p^n,p^m))+1.
\]
\end{proposition}

\begin{proof}
Let $R'/R$ be an extension of degree prime to $p$, let
$\xi_0\in H^1(K_0,G)$ be a descent of $\xi_{R'}$, and let $A/K_0$ be the algebra
associated with $\xi_0$, so that $p^m[A]=0$.
We may embed $R'$ in the $p$-closed field $\wM$. Then $M'=MR'$ has
degree prime to $p$ over $M$, and $A_{M'}\simeq D_{M'}$ since
$[A_{R'}]=(\alpha_0)_{R'}+\sum_i\chi_i\cup(t_i)$.
By Proposition~\ref{lower} if $(p,m)\ne(2,1)$ and
Proposition~\ref{lower-two} if $(p,m)=(2,1)$, $L_{K_1}$ embeds in
$A_{K_1}$ for some finite extension $K_1/K_0$ in $\wM$.
Since $L\subset S$ and $\ind([A]_{L_{K_1}})\mid q$ by Lemma~\ref{embed}, there
is a central simple $S_{K_1}$-algebra $B$ of degree $q$ with class $[A_{S_{K_1}}]$. Let $R_1=R'K_1$. As
$S_{R'}$ splits $A_{R'}$, the variety
$R_{S_{K_1}/K_1}(\SB(B))$ has a point over $R_1$, and as in the proof of
Proposition~\ref{pairs}, the residue field
$K\subset R_1$ of the image of the point satisfies
\begin{equation}\label{typeA-descent}
 [A_K]\in\Br_{p^m}(S_K/K),\qquad \trdeg_{K_0}(K)\le p^n(q-1).
\end{equation}
By \cite[Lemma~4.1]{ChM}, $(\xi_0)_K$ has a lift
$\rho\in H^1(K,T^{(1)})$. If $z\in K^\times$ represents the image of
$\rho$ in $K^\times/\operatorname{N}_{J_K/K}(J_K^\times)$, then
$w(z)-w(u)\in p\,w(Y^\times)$ by Lemma~\ref{typeA-fiber}, as
$(\xi_0)_Y=\xi_Y$.

Since $w(R^\times)=\Z^{r+1}$ and $R_1/R$ is finite with $w(R_1^\times)\subset\Z_{(p)}^{r+1}$,
the group $\Z^{r+1}$ has finite index prime to $p$ in $w(R_1^\times)$. By
Lemma~\ref{specialization} for $(R_1,w)$ and the field $E_0$, on which $w$ is
trivial, the elements $u,t_1,\ldots,t_r$ and the characters
$0,\chi_1,\ldots,\chi_r$, the class $(\alpha_0)_{E_1}$ is the image of a class in
$\Br_{p^m}(S_{K_2}/K_2)$ for a field $K_2\subset\bar R_1\subset E_1$, and
$w(t_i)\in w(K^\times)+p\,w(R_1^\times)$ for all $i$. As
$w(z)-w(u)\in p\,w(Y^\times)$, reduction modulo $p$ maps
$w(K^\times)$ onto $(\Z/p)^{r+1}$. Hence, $w(K^\times)$ has rank $r+1$, and
$\trdeg_F(K_2)+1\le\trdeg_F(K)$ by Lemma~\ref{specialization}(1).
By Corollary~\ref{generic} for $(\alpha_0)_{E_1}$ and
\eqref{typeA-descent},
\[
 h+p^n(q-1)+p^{n-m}\le\trdeg_F(K_2)\le\trdeg_F(K_0)+p^n(q-1)-1.
\]
Hence, $\trdeg_F(K_0)\ge h+p^{n-m}+1$. As $R'/R$ and $\xi_0$ are arbitrary, the
inequality holds over $F$ and hence over $F_0$.
\end{proof}

\begin{proposition}\label{so-six}
If $p=2$, then $\ed(\SL(4)/\mu_2)=\ed_2(\SL(4)/\mu_2)=4$.
\end{proposition}

\begin{proof}
The upper bound follows from \eqref{typeA-upper} and
Remark~\ref{four-two}. For the lower bound, we may replace $F_0$ by an
algebraic closure. Torsors under $\SL(4)/\mu_2\simeq\SO(6)$
correspond to nonsingular quadratic forms of dimension $6$ with trivial
Arf invariant \cite[(29.29)]{KMRT}. Write $[1,b]$ for the binary form
$X^2+XY+bY^2$. For $c\in F_0\setminus\{0,1\}$, the form
\[
 \varphi=[1,(1+c)x]\perp y[1,x]\perp z[1,cx]
\]
over $K=F_0(x,y,z)$ has trivial Arf invariant. As $(1+c)x$, $x$ and
$cx$ have simple poles at infinity, the forms $[1,(1+c)x]$, $[1,x]$
and $[1,cx]$ are anisotropic over $F_0(x)$. The nonzero values of the
three summands of $\varphi$ have valuations in different classes modulo
twice the value group of $F_0(x)((y))((z))$, so $\varphi$ is anisotropic.

Suppose that, for an extension $K'/K((t))$ of odd degree,
$t\varphi_{K'}$ descends to a form $g$ over a field $K_0$ with
$\trdeg_{F_0}(K_0)\le3$. Let $v$ be the
valuation of $K'$ extending the $t$-adic valuation, with
$v(K'^\times)=\Z$. By \eqref{defect}, $v(t)$ and the
residue degree are odd. Hence, $\varphi$ is anisotropic over the residue field
of $K'$ by Springer's theorem \cite[Corollary~18.5]{EKM}, so
$v(t\varphi(a))=v(t)+2\min_iv(a_i)$ is odd for $a\ne0$. For a
nonzero value $s\in K_0$ of $g$, the nonzero values of $g_{K'}$ and $sg_{K'}$
have odd and even valuations, respectively. Thus, $g\perp sg$ is anisotropic over $K'$ and hence
over $K_0$, which contradicts the Tsen--Lang theorem \cite[Theorem~97.7]{EKM}, as
$g\perp sg$ has dimension $12>2^3$.
\end{proof}

\begin{proof}[Proof of Corollary~\ref{typeA}]
The formula follows from \eqref{typeA-upper}
and Proposition~\ref{typeA-lower}, and from Proposition~\ref{so-six} and
Remark~\ref{four-two} if $(p,n,m)=(2,2,1)$. The last statement follows
from Proposition~\ref{so-six}.
\end{proof}

In characteristic $2$, we also have $\ed(\SL(8)/\mu_2)=9$ and
$\ed(\SL(12)/\mu_6)=4$ by~\eqref{typeA-upper}, Remark~\ref{four-two} and
Corollaries~\ref{values}, \ref{twelve} and~\ref{typeA}.


\begin{thebibliography}{99}
\bibitem{ABGV}
A. Auel, E. Brussel, S. Garibaldi and U. Vishne, \emph{Open problems on
central simple algebras}, Transform. Groups \textbf{16} (2011),
no.~1, 219--264.

\bibitem{BC}
A. Babic and V. Chernousov, \emph{Lower bounds for essential dimensions
in characteristic~$2$ via orthogonal representations}, Pacific J. Math.
\textbf{279} (2015), no.~1--2, 37--63.

\bibitem{BaekCR}
S. Baek, \emph{Essential dimension of simple algebras in positive
characteristic}, C. R. Math. Acad. Sci. Paris \textbf{349} (2011),
no.~7--8, 375--378.

\bibitem{BaekInv}
S. Baek, \emph{Essential dimension of simple algebras with
involutions}, Bull. Lond. Math. Soc. \textbf{44} (2012), no.~3, 578--590.

\bibitem{BaekChar2}
S. Baek, \emph{A lower bound on the essential dimension of $\PGL_4$ in
characteristic $2$}, J. Algebra Appl. \textbf{16} (2017), no.~4, 1750063.

\bibitem{Baek}
S. Baek, \emph{Essential $p$-dimension of simple algebras and
noncrossed products of prime exponent}, preprint, arXiv:2611.13747, 2026.

\bibitem{BMinv}
S. Baek and A. S. Merkurjev, \emph{Invariants of simple algebras},
Manuscripta Math. \textbf{129} (2009), no.~4, 409--421.

\bibitem{BM}
S. Baek and A. S. Merkurjev, \emph{Essential dimension of central
simple algebras}, Acta Math. \textbf{209} (2012), no.~1, 1--27.

\bibitem{BGT}
K. J. Becher, N. Grenier-Boley and J.-P. Tignol, \emph{Involutions and
stable subalgebras}, J. Algebra \textbf{493} (2018), 381--409.

\bibitem{Bourbaki}
N. Bourbaki, \emph{Commutative algebra. Chapters 1--7}, Springer-Verlag, 1989.

\bibitem{CMrank}
A. Chapman and K. McKinnie, \emph{Essential dimension, symbol length and
$p$-rank}, Canad. Math. Bull. \textbf{63} (2020), no.~4, 882--890.

\bibitem{CM}
A. Chapman and K. McKinnie, \emph{Essential dimension of central
simple algebras when the characteristic is bad}, Galois J. Algebra
\textbf{2} (2026), no.~1, 1--17.

\bibitem{CQM}
A. Chapman and A. Qu\'eguiner-Mathieu, \emph{Minimal quadratic forms
for the function field of a conic in characteristic~$2$}, in Amitsur
Centennial Symposium, Contemp. Math. \textbf{800}, Amer. Math. Soc.,
2024, 117--127.

\bibitem{ChM}
V. Chernousov and A. Merkurjev, \emph{Essential $p$-dimension of split
simple groups of type~$A_n$}, Math. Ann. \textbf{357} (2013), no.~1,
1--10.

\bibitem{ConradPrasad}
B. Conrad and G. Prasad, \emph{Structure and classification of
pseudo-reductive groups}, in Algebraic groups: structure and actions,
Proc. Sympos. Pure Math. \textbf{94}, Amer. Math. Soc., 2017, 127--276.

\bibitem{EKM}
R. Elman, N. Karpenko and A. Merkurjev,
\emph{The algebraic and geometric theory of quadratic forms},
Amer. Math. Soc. Colloq. Publ. \textbf{56}, Amer. Math. Soc., 2008.

\bibitem{GMS}
S. Garibaldi, A. Merkurjev and J.-P. Serre, \emph{Cohomological
invariants in Galois cohomology}, Univ. Lecture Ser. \textbf{28},
Amer. Math. Soc., 2003.

\bibitem{GS}
P. Gille and T. Szamuely, \emph{Central simple algebras and Galois
cohomology}, Cambridge Stud. Adv. Math. \textbf{101},
Cambridge Univ. Press, 2006.

\bibitem{JW}
B. Jacob and A. Wadsworth,
\emph{Division algebras over Henselian fields},
J. Algebra \textbf{128} (1990), no.~1, 126--179.

\bibitem{KMCD}
N. A. Karpenko and A. S. Merkurjev, \emph{Canonical $p$-dimension
of algebraic groups}, Adv. Math. \textbf{205} (2006), no.~2, 410--433.

\bibitem{KMRT}
M.-A. Knus, A. Merkurjev, M. Rost and J.-P. Tignol,
\emph{The book of involutions},
Amer. Math. Soc. Colloq. Publ. \textbf{44}, Amer. Math. Soc., 1998.

\bibitem{LRRS}
M. Lorenz, Z. Reichstein, L. H. Rowen and D. J. Saltman, \emph{Fields
of definition for division algebras}, J. London Math. Soc. (2)
\textbf{68} (2003), no.~3, 651--670.

\bibitem{LMMR}
R. L\"otscher, M. MacDonald, A. Meyer and Z. Reichstein,
\emph{Essential dimension of algebraic tori},
J. Reine Angew. Math. \textbf{677} (2013), 1--13.

\bibitem{MacDonald}
M. L. MacDonald, \emph{Essential $p$-dimension of the normalizer of a
maximal torus}, Transform. Groups \textbf{16} (2011), no.~4, 1143--1171.

\bibitem{McKinnie}
K. McKinnie, \emph{Indecomposable $p$-algebras and Galois subfields
in generic abelian crossed products}, J. Algebra \textbf{320} (2008),
no.~5, 1887--1907.

\bibitem{McKinnieSymbols}
K. McKinnie, \emph{Essential dimension of generic symbols in
characteristic $p$}, Forum Math. Sigma \textbf{5} (2017), e14.

\bibitem{MerkurjevCM}
A. S. Merkurjev, \emph{Essential dimension}, in Quadratic
forms---algebra, arithmetic, and geometry, Contemp. Math. \textbf{493},
Amer. Math. Soc., 2009, 299--325.

\bibitem{MerkurjevSquare}
A. S. Merkurjev, \emph{Essential $p$-dimension of $\PGL(p^2)$},
J. Amer. Math. Soc. \textbf{23} (2010), no.~3, 693--712.

\bibitem{MerkurjevLower}
A. S. Merkurjev, \emph{A lower bound on the essential dimension of
simple algebras}, Algebra Number Theory \textbf{4} (2010), no.~8, 1055--1076.

\bibitem{MerkurjevSurvey}
A. S. Merkurjev, \emph{Essential dimension: a survey},
Transform. Groups \textbf{18} (2013), no.~2, 415--481.

\bibitem{MRN}
A. Meyer and Z. Reichstein, \emph{The essential dimension of the
normalizer of a maximal torus in the projective linear group},
Algebra Number Theory \textbf{3} (2009), no.~4, 467--487.

\bibitem{MR}
A. Meyer and Z. Reichstein, \emph{An upper bound on the essential
dimension of a central simple algebra}, J. Algebra \textbf{329} (2011),
no.~1, 213--221.

\bibitem{Ofek}
D. Ofek, \emph{Lower bounds on the essential dimension of reductive
groups}, Ann. Sci. \'Ec. Norm. Sup\'er. (4) \textbf{59} (2026),
no.~2, 331--385.

\bibitem{RY}
Z. Reichstein and B. Youssin, \emph{Essential dimensions of algebraic
groups and a resolution theorem for $G$-varieties},
Canad. J. Math. \textbf{52} (2000), no.~5, 1018--1056, with an
appendix by J. Koll\'ar and E. Szab\'o.

\bibitem{Rowen}
L. H. Rowen, \emph{Division algebras of exponent $2$ and
characteristic $2$}, J. Algebra \textbf{90} (1984), no.~1, 71--83.

\bibitem{RS}
L. H. Rowen and D. J. Saltman, \emph{Prime to $p$ extensions of
division algebra}, Israel J. Math. \textbf{78} (1992), no.~2--3, 197--207.

\bibitem{Ruozzi}
A. Ruozzi, \emph{Essential $p$-dimension of $\PGL_n$}, J. Algebra
\textbf{328} (2011), no.~1, 488--494.

\bibitem{SerreLF}
J.-P. Serre, \emph{Local fields}, Grad. Texts in Math. \textbf{67},
Springer-Verlag, 1979.

\bibitem{SerreTopics}
J.-P. Serre, \emph{Topics in Galois theory}, Res. Notes Math.
\textbf{1}, Jones and Bartlett, 1992.

\bibitem{Wadsworth}
A. R. Wadsworth, \emph{Valuation theory on finite dimensional division
algebras}, in Valuation theory and its applications, Vol.~I, Fields Inst.
Commun. \textbf{32}, Amer. Math. Soc., 2002, 385--449.

\end{thebibliography}
\end{document}